\documentclass[11pt,a4paper]{article}

\usepackage[T1]{fontenc}
\usepackage[utf8]{inputenc}
\IfFileExists{lmodern.sty}{\usepackage{lmodern}}{}
\usepackage[english]{babel}
\usepackage{amsmath,amssymb,amsthm}
\usepackage{booktabs}
\usepackage{enumitem}
\usepackage[margin=2.6cm]{geometry}
\usepackage[colorlinks=true,linkcolor=blue,citecolor=blue]{hyperref}
\newtheorem{theorem}{Theorem}[section]
\newtheorem{lemma}[theorem]{Lemma}
\newtheorem{proposition}[theorem]{Proposition}
\newtheorem{corollary}[theorem]{Corollary}
\theoremstyle{definition}
\newtheorem{definition}[theorem]{Definition}
\newtheorem{remark}[theorem]{Remark}

\newcommand{\cA}{\mathcal A}
\newcommand{\cB}{\mathcal B}
\newcommand{\E}{\mathbb E}
\renewcommand{\P}{\mathbb P}
\newcommand{\R}{\mathbb R}
\newcommand{\Sd}{\mathbb S^d}
\newcommand{\conv}{\operatorname{conv}}

\title{The Active Ranking Algorithm of Jamieson and Nowak:\\ exact constant, Poisson zero cells,\\ and the refutation of the $O(d\log n)$ bound}
\author{Olivier Bodini\\[2pt]\small LAGA, CNRS UMR 7539, Sorbonne Paris Nord University}
\date{Draft, November 2026}

\begin{document}
\maketitle

\begin{abstract}
A hidden reference point $r$ ranks $n$ objects by increasing distance, and the goal is to recover this ranking using queries of the form “is $x$ closer to $r$ than $y$?”. Jamieson and Nowak proposed an insertion algorithm and claimed that it makes, on average, $O(d\log n)$ queries for every configuration in general position in $\R^d$, when the ranking is uniform among the realizable rankings; their proof relies on a false lemma. We identify the exact constant governing this cost for random configurations, and show that the linear dependence on $d$ is false.

For i.i.d. points uniformly distributed on the sphere $\Sd$, $\E[M_n]\sim2F_d\ln n$, where $F_d\sim\sqrt{2\pi/3}\,d^{3/2}$ is the expected number of facets of the zero cell of an isotropic Poisson hyperplane tessellation of $\R^d$. For i.i.d. points with a density bounded above and below on a convex body in $\R^d$, $\E[M_n]\sim2\big(\int F_f\,d\nu_f\big)\ln n$, where $\nu_f$ is the distribution of the vertex defined by $d$ random bisectors and $F_f(z)$ is the expected number of facets of an anisotropic zero cell; this constant is at most $\pi^2$ in dimension~$2$. When the distribution is rotation-invariant, it is at least $2F_{d-1}$. Thus, for every $d\ge3$, there are configurations in general position for which every insertion procedure makes, on average, at least $(2F_{d-1}-\varepsilon)\ln n$ queries, and no bound of the form $C\,d\log n$ with an absolute constant $C$ is possible.

The proofs combine a polar representation of the cell of a fixed point, a Poisson limit theorem, transfer lemmas between a uniformly chosen cell and a random point, a paraboloid lifting that makes the estimates uniform over the position of the reference point, and a projection lemma.
\end{abstract}

%======================================================================
\section{Introduction}
%======================================================================

\paragraph{The problem.}
Let $x_1,\dots,x_n$ be objects and let $r$ be an unknown reference point. Ranking the objects by their distance from $r$ is the Coombs unfolding model~\cite{Coo60}. In $\R^d$, it is determined by the cell containing $r$ in the arrangement of the $\binom n2$ bisectors, and there are $\Theta(n^{2d})$ realizable rankings~\cite{GT77}. A query $q_{xy}$ indicates on which side of the bisector of $x$ and $y$ the point $r$ lies. For a uniform ranking, every algorithm makes at least the logarithm base $2$ of the number of realizable rankings in expectation, that is, approximately $2d\log_2n$ queries.

\paragraph{The statement of Jamieson and Nowak.}
Jamieson and Nowak~\cite{JN11} process the objects in a uniformly random order and insert each new object into the ranking of the preceding objects, examining them in insertion order and asking only those queries whose answers are not implied by previous answers. Their Theorem~3 states that, for every configuration in general position in $\R^d$ and a uniform ranking, $\E[M_n]\le\lceil2da\rceil\log_2n$, where $a$ is a constant claimed to be independent of $k$; their abstract advertises “only slightly more than $d\log n$” queries. The proof relies on a uniformity lemma that is already false in dimension~$1$ (Remark~\ref{rem:JN3}); the same argument is reproduced in~\cite[Lemma~2.9]{Jam15} and~\cite[Lemma~29]{KSYC20}. Worst-case bounds of $\tilde O(d\log n)$ are known for point location in hyperplane arrangements, but they use queries richer than the comparisons $q_{xy}$~\cite{KLM18,HKLM20}.

\paragraph{Models.}
In the \emph{spherical model}, the objects are i.i.d. and uniform on $\Sd\subset\R^{d+1}$, the reference point belongs to $\Sd$, and the objects are ranked in decreasing order of $\langle r,x_i\rangle$. This is the model of~\cite{JN11} in dimension $d+1$ for cospherical objects, up to the general-position assumption (Section~\ref{sec:discussion}). In the \emph{Euclidean model}, the objects are i.i.d. with density $f$ on a convex body $K\subset\R^d$, where $\lambda\le f\le\Lambda$ for constants $0<\lambda\le\Lambda$. In both cases, conditional on the configuration, the ranking is uniform among the cells of the bisector arrangement, which is exactly the distribution considered in~\cite{JN11}; the expectation is taken over the configuration, the ranking, and the insertion order.

\paragraph{Constants.}
For $M\ge1$, let $y_0,y_1,\dots,y_M$ be i.i.d. uniform on $\Sd$, and fix $z\in\Sd$. Let $D_Y(z)$ denote the cell containing $z$ in the arrangement of the bisectors of $Y=\{y_1,\dots,y_M\}$, let $s(D)$ be the number of facets of a cell $D$, and let $\kappa$ be the number of indices $i\ge1$ such that the bisector of $y_0$ and $y_i$ intersects $D_Y(z)$. Set
\[
S_d(M)=\E\,s(D_Y(z)),\qquad R_d(M)=(M+1)\,\E[\kappa],\qquad R_d=\sup_{M\ge1}R_d(M).
\]
By exchangeability, $R_d(M)$ is the expected number of relocations of the cell containing $z$ in the arrangement of the $M+1$ points (Remark~\ref{rem:R}). Let $Z_d$ denote the zero cell of a stationary isotropic Poisson hyperplane tessellation of $\R^d$, and
\[
F_d=\E f_{d-1}(Z_d)=\pi A[d,1],\qquad A[n,k]=\frac{n!}{(n-k)!}\,\frac1\pi\int_{-\infty}^{+\infty}(\cosh x)^{-n-1}\Big(\frac\pi2+\mathrm ix\Big)^{n-k}dx ,
\]
the exact formula is due to Kabluchko~\cite{Kab20}, while the asymptotic estimate $F_d\sim\sqrt{2\pi/3}\,d^{3/2}$ is from~\cite{Kab23}. We have $F_2=\pi^2/2\approx4.935$, $F_3=\frac23\pi^2+2\approx8.580$, and $F_4\approx12.820$.

\paragraph{Main results.}

\begin{theorem}[spherical model]\label{thm:equiv}
For every $d\ge2$, in the spherical model,
\[
\lim_{n\to\infty}\frac{\E[M_n]}{\ln n}=2F_d ,\qquad\text{with}\qquad 2F_d\sim2\sqrt{2\pi/3}\,d^{3/2}\quad(d\to\infty).
\]
\end{theorem}

The cost relative to the information-theoretic lower bound, approximately $2d\log_2n$, therefore tends to $F_d\ln2/d$: approximately $1.71$ for $d=2$, and this ratio grows like $\sqrt d$.

\begin{theorem}[Euclidean model]\label{thm:euclintro}
Let $d\ge2$. In the Euclidean model, $\E[M_n]\le C(1+\ln n)$ for a constant $C$ depending only on $d$, $K$, and $f$, and
\[
\lim_{n\to\infty}\frac{\E[M_n]}{\ln n}=2\int_{\R^d}F_f(z)\,\nu_f(dz),
\]
where $\nu_f$ is the distribution of the intersection point of the bisectors of $d$ disjoint pairs of i.i.d. points with density $f$, and $F_f(z)$ is the expected number of facets of the zero cell of a stationary Poisson tessellation whose even directional distribution $\Theta_z$ is defined in~\eqref{eq:Thetaz}. In dimension~$2$, this constant is at most $\pi^2$; in dimension~$3$, it is at most $2F_3$.
\end{theorem}

\begin{theorem}[refutation of the linear bound in $d$]\label{thm:contre}
Let $d\ge3$, and assume that $K$ and $f$ are invariant under rotations about the origin, for example when $f$ is uniform on a ball. For the algorithm of~\cite{JN11}, and more generally for any procedure that inserts the objects in a uniformly random order, $\liminf_n\E[M_n]/\ln n\ge2F_{d-1}$. Consequently, for every $\varepsilon>0$ and all sufficiently large $n$, there exists a configuration of $n$ objects in general position in $\R^d$ for which the algorithm makes, on average, at least $(2F_{d-1}-\varepsilon)\ln n$ queries under a uniform ranking. In particular, there is no absolute constant $C$ such that $\E[M_n]\le C\,d\log n+K_d$ for every configuration in general position, and Theorem~3 of~\cite{JN11} is false if its constant $a$ does not depend on $d$.
\end{theorem}

Theorem~\ref{thm:equiv} combines a non-asymptotic upper bound and a lower bound. The upper bound is part~(ii) of the following theorem, and Theorem~\ref{thm:limite} identifies its constant.

\begin{theorem}\label{thm:main}
Let $d\ge2$. In the spherical model:
\begin{enumerate}[label=(\roman*),nosep]
\item $\E[M_n]\le R_d\,(1+\ln n)+K_d$ for every $n\ge d+2$, where $K_d$ depends only on $d$ and $R_d<\infty$;
\item $\displaystyle\limsup_{n\to\infty}\frac{\E[M_n]}{\ln n}\le 2F_d$.
\end{enumerate}
\end{theorem}

\begin{theorem}\label{thm:limite}
For every $d\ge2$, $\lim_{M\to\infty}S_d(M)=F_d$ and $\lim_{M\to\infty}R_d(M)=2F_d$. In particular, $R_d\ge2F_d$.
\end{theorem}

\paragraph{Method.}
\begin{enumerate}[nosep]
\item \emph{Insertion cost.} The number of queries in an insertion is a record count in a uniformly random permutation; it lies between $\mathbf 1_{\{\mu_k\ge1\}}$ and $\mu_k$, the number of chords of the new object that intersect the current cell (Lemmas~\ref{lem:muk} and~\ref{lem:records}).
\item \emph{Fixed point.} In a general height model, the cell of a fixed point is the polar of the convex hull of the normalized consecutive differences (Lemma~\ref{lem:polaire}), and simple density assumptions provide all the required bounds (Section~\ref{sec:pointfixe}).
\item \emph{Poisson limit.} After rescaling, the cloud of differences converges to a Poisson process whose convex hull is, up to scale, the polar of a zero cell~\cite{KTZ20,Kab23}. A double-counting argument relates relocations to facets (Proposition~\ref{prop:reloc-facettes}).
\item \emph{Upper bound.} We replace the fine cell by a fixed point facing independent points, associating with it a vertex that depends on only $2d$ objects (Lemmas~\ref{lem:selection} and~\ref{lem:rep}).
\item \emph{Lower bound.} The distribution of a uniformly chosen fine cell dominates, up to an explicit factor, surface measure on the sphere (Lemma~\ref{lem:transfert}), or the law $\nu_f$ of vertices formed by $d$ pairs in the Euclidean case (Lemma~\ref{lem:transE}).
\item \emph{Uniformity.} The lifting $y\mapsto(y,\kappa|y|^2)$ transforms the Euclidean fixed point into a fixed point in a height model on the sphere; reference points, including points at infinity, describe a compact closed hemisphere on which the assumptions hold uniformly (Proposition~\ref{prop:verif}).
\item \emph{Refutation.} For a radial distribution, projection onto the hyperplane orthogonal to $z$ makes the anisotropic zero cell isotropic in dimension $d-1$, yielding $F_f(z)\ge F_{d-1}$ (Lemma~\ref{lem:proj}).
\end{enumerate}

\paragraph{Outline.}
Sections~\ref{sec:cadre} and~\ref{sec:algo} establish the geometric framework and describe the algorithm. Section~\ref{sec:pointfixe} studies the cell of a fixed point in a general height model, and Section~\ref{sec:limite} establishes its Poisson limit in the spherical model. Sections~\ref{sec:selection} and~\ref{sec:equiv} prove the upper and lower bounds in the spherical model. Section~\ref{sec:eucl} treats the Euclidean model and proves Theorems~\ref{thm:euclintro} and~\ref{thm:contre}. Section~\ref{sec:discussion} gathers numerical data and discusses the scope of the results, while Section~\ref{sec:conclusion} lists open questions.

%======================================================================
\section{Geometric framework}\label{sec:cadre}
%======================================================================

Let $O=\{x_1,\dots,x_n\}\subset\Sd$. For $x\ne y$, the bisecting great sphere is $H_{xy}=\{r\in\Sd:\langle r,x-y\rangle=0\}$. For $W\subseteq O$, let $\cA_W$ denote the arrangement of the $H_{xy}$, $x,y\in W$; its \emph{cells} are the connected components of the complement. The cells of $\cA_O$ are called \emph{fine cells}, and $q$ denotes their number. For a fine cell $c$ (respectively, a point $z$ lying on no bisector), $D_W(c)$ (respectively, $D_W(z)$) is the cell of $\cA_W$ that contains it.

\begin{definition}[general position]
$O$ is in \emph{general position} if, for every family $\cB$ of pairwise disjoint subsets of $O$, each of cardinality at least $2$, with $k(\cB):=\sum_{B\in\cB}(|B|-1)\le d+1$, and every choice of roots $b_B\in B$, the vectors $x-b_B$ ($B\in\cB$, $x\in B\setminus\{b_B\}$) are linearly independent.
\end{definition}

\begin{lemma}\label{lem:pg}
I.i.d. points uniformly distributed on $\Sd$ are almost surely in general position.
\end{lemma}

\begin{proof}
Each condition is the non-vanishing of a minor, which is a polynomial function of the coordinates. This minor is not identically zero on $(\Sd)^n$: place all the roots at a point $p_0$ and the remaining $k(\cB)$ points at points $p_1,\dots,p_k\in\Sd$ that are affinely independent together with $p_0$, which is possible because $\Sd$ is not contained in any affine hyperplane. A real-analytic function that is not identically zero on the connected manifold $(\Sd)^n$ vanishes only on a null set.
\end{proof}

From now on, assume that $O$ is in general position and $n\ge d+2$. For a family $\cB$, set $E(\cB)=\{r\in\Sd:\langle r,\cdot\rangle$ is constant on each block$\}$.

\begin{lemma}\label{lem:structure}
\begin{enumerate}[label=(\roman*),nosep]
\item If $k(\cB)\le d$, then $E(\cB)$ is a great subsphere of dimension $d-k(\cB)$; for $k(\cB)=d$, it is a pair of antipodal points, and distinct rank-$d$ families yield disjoint pairs. These points are the \emph{vertices} of $\cA_O$; let $V$ denote their set.
\item The bisectors passing through a vertex $v\in E(\cB)$ are exactly the $H_{xy}$ with $x,y$ in the same block of $\cB$. Set $Q_v=\bigcup\cB$; then $|Q_v|\le2d$, and $v$ is a function of the positions of the objects in $Q_v$.
\item Every fine cell has a vertex in its closure.
\item $q$ depends only on $n$ and $d$, and $|V|\le2q$.
\end{enumerate}
\end{lemma}

\begin{proof}
(i) $E(\cB)=L(\cB)\cap\Sd$, where $L(\cB)=\{r:\langle r,x-b_B\rangle=0\}$ has codimension $k(\cB)$. If two distinct rank-$d$ families had a common point, that point would belong to $L(\cB'')$, where $\cB''$ is the family of connected components of the graph obtained by combining their relations; this family has rank at least $d+1$, and a subfamily of rank $d+1$ yields $L=\{0\}$.
(ii) An additional bisector through $v$ would similarly yield a rank-$(d+1)$ family containing $v$.
(iii) The associated central arrangement in $\R^{d+1}$ is essential (a block of $d+2$ objects provides $d+1$ linearly independent normals); its regions are pointed cones, and an extreme ray is contained in a rank-$d$ subspace of the intersection lattice, hence determines a vertex.
(iv) By (i) and (ii), the intersection lattice is determined by general position, and $q=\sum_X|\mu(X)|$ by Zaslavsky’s theorem~\cite{Zas75,Sta07}. Since $\mu$ does not vanish on a geometric lattice~\cite{Rot64}, each element of rank $d$, which yields two vertices, contributes at least $1$ to $q$.
\end{proof}

\begin{lemma}[consecutive constraints]\label{lem:adjacent}
If the objects of $W$ are ranked $w_1\succ\dots\succ w_m$ in a cell $D$ of $\cA_W$, then $D=\Sd\cap\bigcap_{i<m}\{\langle r,w_i-w_{i+1}\rangle>0\}$.
\end{lemma}

\begin{lemma}[nested chords]\label{lem:cordes}
Let $S\subseteq O$, $o\notin S$, and let $D$ be a cell of $\cA_S$. The bisectors $H_{ox}$, $x\in S$, that intersect $D$ are pairwise disjoint within $D$, and the slices they cut out in $D$ are linearly ordered.
\end{lemma}

\begin{proof}
We have $H_{ox}\cap H_{oy}\subseteq H_{xy}$, which does not intersect $D$, and the sets $\{r\in D:x_j\succ o\}$ are nested along the ranking of $S$ in $D$.
\end{proof}

Lemmas~\ref{lem:adjacent} and~\ref{lem:cordes} use only the fact that the ranking is induced by the linear form $\langle r,\cdot\rangle$: they therefore hold for arbitrary points in $\R^{d+1}$, with the great spheres $\{\langle r,P_i-P_j\rangle=0\}$ replacing the bisectors.

%======================================================================
\section{The algorithm}\label{sec:algo}
%======================================================================

Draw a uniformly random order $\sigma_1,\dots,\sigma_n$ of the objects. For $k=1,\dots,n-1$, insert $o=\sigma_{k+1}$ into the known ranking of $S=\{\sigma_1,\dots,\sigma_k\}$ by examining $\sigma_1,\dots,\sigma_k$ in this order and asking $q_{ox}$ if and only if $H_{ox}$ intersects the interior of the current cell, namely the cell containing $r$ in the arrangement formed by $\cA_S$ and the already queried $H_{oy}$. Let $M_n$ be the total number of queries, let $c$ be the fine cell containing $r$, and set
\[
\mu_k=\#\{x\in S:\ H_{ox}\cap D_S(c)\ne\varnothing\}.
\]

\begin{lemma}\label{lem:muk}
Inserting $\sigma_{k+1}$ requires at most $\mu_k$ queries. Hence $M_n\le\sum_{k=1}^{n-1}\mu_k$.
\end{lemma}

\begin{proof}
The current cell is contained in $D_S(c)$; a query $q_{ox}$ is asked only if $H_{ox}$ intersects that cell, and hence intersects $D_S(c)$, and each $x$ is queried at most once.
\end{proof}

This lemma does not depend on the order in which the objects of $S$ are examined; it therefore also applies to the variant in which this order is resampled at each insertion. The exact cost of an insertion can be described in terms of records.

\begin{lemma}[exact insertion cost]\label{lem:records}
Fix the configuration, the fine cell $c$, and the set $S$, and let $Q_{k+1}$ be the number of queries asked when inserting $o=\sigma_{k+1}$. The $\mu_k$ chords $H_{ox}$ that intersect $D_S(c)$ split into $m_-$ chords on one side of the slice containing $c$ and $m_+$ on the other (Lemma~\ref{lem:cordes}), with $m_-+m_+=\mu_k$. A chord is queried if and only if, when it is examined, it is closer to the slice containing $c$ than all previously examined chords on its side. Consequently, since the examination order of $S$ is uniform conditional on $S$,
\[
\E[Q_{k+1}\mid O,c,S,o]=H_{m_-}+H_{m_+},\qquad\text{and}\qquad \mathbf 1_{\{\mu_k\ge1\}}\le Q_{k+1}\le\mu_k ,
\]
where $H_j=\sum_{i\le j}1/i$ is the $j$th harmonic number.
\end{lemma}

\begin{proof}
Order the chords on each side by their proximity to the slice containing $c$; the regions they delimit in $D_S(c)$ are nested (Lemma~\ref{lem:cordes}). After a set $E$ of chords on that side has been examined, the current region is bounded on that side by the closest chord in $E$: a chord in $E$ that was not queried lay beyond the current boundary when it was examined. Thus a chord is queried if and only if it is closer than all previously examined chords on its side, that is, if it is a record in the examination order restricted to that side. Chords on the other side and chords that do not intersect $D_S(c)$ play no role. The examination order, which is the insertion order restricted to $S$, is uniform conditional on $S$ and independent of $(O,c,o)$; the expected number of records in a uniformly random permutation of $m$ elements is $H_m$. Finally, if $\mu_k\ge1$, the first chord examined among those intersecting $D_S(c)$ is queried, since no query has yet reduced $D_S(c)$.
\end{proof}

\begin{remark}[Lemma~3 of~\cite{JN11}]\label{rem:JN3}
Take $n=3$ objects $0,1,10$ in $\R$. Their bisectors are $\tfrac12$, $5$, and $\tfrac{11}2$, and the four fine cells $(-\infty,\tfrac12)$, $(\tfrac12,5)$, $(5,\tfrac{11}2)$, and $(\tfrac{11}2,+\infty)$ induce the rankings $0\prec1\prec10$, $1\prec0\prec10$, $1\prec10\prec0$, and $10\prec1\prec0$. Choose a fine cell uniformly at random and, independently, choose a pair $S$ uniformly among the three pairs. The six pairs $(S,\text{ranking induced on }S)$ have the following probabilities.
\begin{center}
\begin{tabular}{lcc}
\toprule
$S$ & first order & second order\\
\midrule
$\{0,1\}$ & $0\prec1$ : $1/12$ & $1\prec0$ : $1/4$\\
$\{0,10\}$ & $0\prec10$ : $1/6$ & $10\prec0$ : $1/6$\\
$\{1,10\}$ & $1\prec10$ : $1/4$ & $10\prec1$ : $1/12$\\
\bottomrule
\end{tabular}
\end{center}
Both orders of each pair are realizable, but neither the joint distribution nor the conditional distribution given $S$ is uniform: for example, $\P(0\prec1\mid S=\{0,1\})=1/4$. Thus the uniformity lemma for the induced ranking, on which the proof in~\cite{JN11} relies, is false, whether the subset is fixed or sampled uniformly.
\end{remark}

%======================================================================
\section{The cell of a fixed point: a height model}\label{sec:pointfixe}
%======================================================================

We study the cell of a fixed point in a framework that covers the spherical model and, after lifting, the Euclidean model (Section~\ref{sec:eucl}).

\paragraph{Deterministic setting.}
Let $w\in\Sd$ and let $Y=\{P_1,\dots,P_M\}\subset\R^{d+1}$ be points with distinct \emph{heights} $h_i=\langle w,P_i\rangle$, indexed so that $h_1>\dots>h_M$. Write $P^\perp=P-\langle w,P\rangle w$ for the transverse component, let $D_Y(w)$ be the cell containing $w$ in the arrangement of great spheres $\{r\in\Sd:\langle r,P_i-P_j\rangle=0\}$, and, for $k<M$, set
\[
\Delta h_k=h_k-h_{k+1},\qquad g_k=\frac{P_{k+1}^\perp-P_k^\perp}{\Delta h_k}\in w^\perp\simeq\R^d .
\]
In the spherical model, $P_i=y_i$ and $w=z$; the great spheres are the bisectors.

\begin{lemma}[polar representation]\label{lem:polaire}
Identify the hemisphere $U_w=\{r\in\Sd:\langle r,w\rangle>0\}$ with $w^\perp$ by the gnomonic chart $r\mapsto r/\langle r,w\rangle-w$. The image of $D_Y(w)\cap U_w$ is $\{x\in w^\perp:\ \langle x,g_k\rangle<1,\ k<M\}$. If $0$ lies in the interior of $\conv\{g_k\}$, then $D_Y(w)\subset U_w$, its image is bounded, and $s(D_Y(w))$ is the number of vertices of $\conv\{g_k\}$.
\end{lemma}

\begin{proof}
By Lemma~\ref{lem:adjacent}, $D_Y(w)=\{r:\langle r,P_k-P_{k+1}\rangle>0,\ k<M\}$, and $P_k-P_{k+1}=\Delta h_k(w-g_k)$. For $r$ proportional to $w+x$, the condition is equivalent to $\langle x,g_k\rangle<1$. If the origin lies in the interior of the convex hull, this polyhedron is bounded; since $D_Y(w)$ is a connected intersection of open hemispheres, it cannot meet the boundary of $U_w$, and hence $D_Y(w)\subset U_w$. The polyhedron is the polar of the convex hull, and polarity exchanges facets and vertices.
\end{proof}

Fix spherical caps $\Theta_1,\dots,\Theta_{N_d}$ of angular radius $\pi/6$ covering the unit sphere of $w^\perp$, with centres $e_j$, and let $\Theta'_j$ be the cap centred at $e_j$ with radius $\pi/12$. For finite $G\subset w^\perp$, set $\rho^*(G)=\min_j\max\{|g|:\ g\in G,\ g/|g|\in\Theta_j\}$, with $\max\varnothing=0$, and write $\rho^*=\rho^*(\{g_k\})$.

\begin{lemma}[ball inclusion and confinement]\label{lem:boule}
For every finite $G$, $\conv G\supseteq B(0,\rho^*(G)/2)$. In particular, if $\rho^*>0$:
\begin{enumerate}[label=(\roman*),nosep]
\item $s(D_Y(w))\le\#\{k:\ |g_k|\ge\rho^*/2\}$ ;
\item the gnomonic image of $D_Y(w)$ is contained in $B(0,2/\rho^*)$;
\item for $P_a,P_b\in\R^{d+1}$, if the great sphere $\{\langle r,P_a-P_b\rangle=0\}$ intersects $D_Y(w)$, then $|\langle w,P_a-P_b\rangle|<(2/\rho^*)\,|P_a^\perp-P_b^\perp|$.
\end{enumerate}
\end{lemma}

\begin{proof}
For a unit vector $u$, the cap containing $u$ contains the direction of some $g\in G$ with norm at least $\rho^*(G)$, making an angle at most $\pi/3$ with $u$; hence the support function of $\conv G$ is at least $\rho^*(G)/2$. (i) Every point of norm $<\rho^*/2$ lies in the interior of the convex hull. (ii) If $|x|\ge2/\rho^*$, the point $(\rho^*/2)x/|x|$ in the convex hull is a convex combination of the $g_k$, so one of them satisfies $\langle x,g_k\rangle\ge1$. (iii) For $r$ proportional to $w+x$ in the cell, $\langle r,P_a-P_b\rangle$ has the same sign as $\langle w,P_a-P_b\rangle+\langle x,P_a^\perp-P_b^\perp\rangle$, with $|x|<2/\rho^*$.
\end{proof}

\paragraph{Random setting.}

\begin{definition}\label{def:hauteurs}
Let $\mu$ be a probability distribution on $\R^{d+1}$ such that $|P|\le B$ almost surely. For $P\sim\mu$, write $h=\langle w,P\rangle$ for its height. We say that $(\mu,w)$ satisfies assumptions (A), with parameters $(\bar c,a,\ell_0,\ell_1,\tau_0,\beta)$, if:
\begin{enumerate}[label=(A\arabic*),nosep]
\setcounter{enumi}{-1}
\item for i.i.d. points with law $\mu$, almost surely the heights are distinct and the great spheres $\{\langle r,P_i-P_j\rangle=0\}$ are pairwise distinct;
\item the height has a density $\phi\le\bar c$;
\item there is an interval $J$ of length $\ell_0$ on which $\phi\ge a$;
\item there are regular conditional distributions $Q_h$ of $P$ given its height such that, for almost every $h,h'\in J$ with $|h-h'|\le\tau_0$ and every open cap $\mathcal C$ of radius $\pi/12$ on the unit sphere of $w^\perp$,
\[
Q_h\otimes Q_{h'}\Big(\big\{(P,P'):\ |P'^\perp-P^\perp|\ge\ell_1,\ \tfrac{P'^\perp-P^\perp}{|P'^\perp-P^\perp|}\in\mathcal C\big\}\Big)\ \ge\ \beta .
\]
\end{enumerate}
\end{definition}

We say that a pair $(P,P')$ \emph{cuts} a cell $D$ if the great sphere $\{\langle r,P-P'\rangle=0\}$ intersects $D$. Throughout the remainder of this section, $(\mu,w)$ satisfies (A), and $P_0,P_1,\dots,P_M$ are i.i.d. with law $\mu$, with $Y=\{P_1,\dots,P_M\}$. The constants $A_*,\gamma,C$ depend only on $d$, $B$, and the parameters. Set $S(M)=\E\,s(D_Y(w))$, let $\kappa$ be the number of indices $i\ge1$ such that $(P_0,P_i)$ cuts $D_Y(w)$, and set $R(M)=(M+1)\E\kappa$. For $t>0$, let $\nu_Y(t)=\#\{1\le i<j\le M:\ |h_i-h_j|<t\}$. Expanding the square according to whether two pairs are equal, share an index, or are disjoint, (A1) yields, for every $t>0$,
\begin{equation}\label{eq:nu}
\E\nu_Y(t)\le\bar cM^2t,
\qquad
\E\nu_Y(t)^2\le C\big(M^2t+M^4t^2\big).
\end{equation}

\begin{lemma}[lower-tail bound for $\rho^*$]\label{lem:inf}
For every $M\ge2$ and every $T\ge A_*M$, $\P(\rho^*<T)\le Ce^{-\gamma M^2/T}$. Moreover, for every deterministic interval $I$ of length at most $16B/T$, if $N_I=\#\{i:\ h_i\in I\}$, then $\E[N_I\mathbf 1_{\{\rho^*<T\}}]\le Ce^{-\gamma M^2/T}\,\E[N_I]$.
\end{lemma}

\begin{proof}
Fix a cap $\Theta_j$. Set $\tau=\ell_1/T$, and partition $J$ into $L$ intervals $J_1,\dots,J_L$ of equal length $\ell\in[\tau/2,\tau]$. Choose $A_*$ so that, whenever $T\ge A_*M$, we have $\tau\le\tau_0$, $M\bar c\tau\le1/2$, and $L\ge2(32B/\ell_1+2)$, the latter quantity being an upper bound on the number of intervals $J_l$ intersected by an interval of length $16B/T$.

($\star$) If an interval $J_l$ contains at least two sample heights, the two largest heights in $J_l$ are consecutive in the ordering of all heights; the corresponding vector is therefore one of the $g_k$.

\smallskip
We prove the following estimate, which contains both assertions. Let $\mathcal J'$ be a collection of at least $L/2$ intervals $J_l$. Suppose the sample contains $M'\ge M/2$ i.i.d. points whose height distribution has a density between $a$ and $2\bar c$ on $\bigcup\mathcal J'$, and whose conditional law given the height is $Q_h$; suppose that the remaining points have heights outside $\bigcup\mathcal J'$. Then
\begin{equation}\label{eq:noyau}
\P\big(\text{no }g_k\text{ with direction in }\Theta_j\text{ and norm at least }T\big)\le Ce^{-\gamma M^2/T}.
\end{equation}
For $J_l\in\mathcal J'$, the number of the $M'$ points in $J_l$ has mean $\lambda_l\in[Ma\tau/4,\,2\bar cM\tau]\subset(0,1]$, and is therefore at least $2$ with probability at least $\lambda_l^2/16$. The number $Z$ of intervals in $\mathcal J'$ containing at least two of these points satisfies $\E Z\ge\frac L2\cdot\frac{(Ma\tau/4)^2}{16}\ge c\,M^2\tau$, since $L\tau\ge\ell_0$. The occupancy counts in a multinomial sample are negatively associated~\cite{DR98}, as are the indicators of the events “occupancy $\ge2$”; a Chernoff bound gives $\P(Z<\E Z/2)\le e^{-\E Z/8}$. In each interval of $\mathcal J'$ containing at least two of these points, and hence no other sample point, retain the two largest heights; by ($\star$), they are consecutive in the full sample, and the selected pairs are disjoint. Conditional on all heights, the points are independent with laws $Q_{h_i}$. By (A3), applied to the cap $\Theta'_j\subset\Theta_j$, each pair independently yields, with probability at least $\beta$, a vector $P'^\perp-P^\perp$ whose direction lies in $\Theta_j$ and whose norm is at least $\ell_1$. Since $0<\Delta h\le\tau$, the corresponding vector $g$ has the same direction and norm at least $\ell_1/\tau=T$. Thus the probability in~\eqref{eq:noyau} is at most $e^{-\E Z/8}+e^{-\beta\E Z/2}$.

\emph{First assertion.} Apply~\eqref{eq:noyau} with all intervals and all $M$ points, and then sum over the $N_d$ caps.

\emph{Second assertion.} We have $p_I=\P(h_1\in I)\le16B\bar c/T\le1/2$, after increasing $A_*$ if necessary. Condition on the indices and positions of the points whose heights lie in $I$, and assume $N_I\le M/2$. The remaining points are i.i.d., independent of the conditioned points, with height density $\phi\mathbf 1_{\{h\notin I\}}/(1-p_I)$, which lies between $a$ and $2\bar c$ on $J\setminus I$, and with conditional laws $Q_h$. Let $\mathcal J'$ be the set of intervals $J_l$ that do not intersect $I$; it contains at least $L/2$ intervals. The conditioned points have heights in $I$, outside $\bigcup\mathcal J'$, and~\eqref{eq:noyau} gives $\P(\rho^*<T\mid\text{points in }I)\le Ce^{-\gamma M^2/T}$ on $\{N_I\le M/2\}$, uniformly. Multiply by $N_I$ and integrate. Finally, $N_I$ is binomial with mean $Mp_I\le16B\bar c/A_*$, and $\E[N_I\mathbf 1_{\{N_I>M/2\}}]\le Ce^{-cM}\E N_I\le Ce^{-\gamma M^2/T}\E N_I$, since $M^2/T\le M/A_*$.
\end{proof}

In what follows, set $T_j=2^{-j}M^2$ and let $J_*$ be the largest integer such that $T_{J_*}\ge A_*M$.

\begin{proposition}[fixed-point bounds]\label{prop:pointfixe}
For every $M\ge1$:
\begin{enumerate}[label=(\roman*),nosep]
\item $S(M)\le C$, and, for every $j_0\ge0$, $\E\big[s(D_Y(w))\mathbf 1_{\{\rho^*<T_{j_0}\}}\big]\le C\sum_{j\ge j_0}2^je^{-\gamma2^{j-1}}+CMe^{-\gamma M/(2A_*)}$;
\item for every $\theta\in\R$, $\E\,\#\{i:\ |h_i-\theta|<4B/\rho^*\}\le C/M$, and $\E\min(1,1/\rho^*)\le C/M^2$;
\item for fixed $P_a,P_b$ of norm at most $B$, the expected number of indices $i$ such that $(P_a,P_i)$ cuts $D_Y(w)$ is at most $C/M$, the probability that $(P_0,P_b)$ cuts $D_Y(w)$ is at most $C/M^2$, and $R(M)\le C$.
\end{enumerate}
\end{proposition}

\begin{proof}
If $M<A_*$, the bounds are trivial. We split according to whether $\rho^*\ge T_0$, $T_{j+1}\le\rho^*<T_j$ ($0\le j<J_*$), or $\rho^*<T_{J_*}$.

(i) On $\{\rho^*>0\}$, Lemma~\ref{lem:boule}(i) gives $s\le\#\{k:\Delta h_k\le4B/\rho^*\}\le\nu_Y(4B/\rho^*)$, since $|P_{k+1}^\perp-P_k^\perp|\le2B$. On $\{\rho^*<T_{J_*}\}$, use $s\le M$. On $\{T_{j+1}\le\rho^*<T_j\}$, Cauchy--Schwarz,~\eqref{eq:nu}, and Lemma~\ref{lem:inf} give $\E[\nu_Y(4B/T_{j+1})\mathbf 1_{\{\rho^*<T_j\}}]\le C2^je^{-\gamma2^{j-1}}$. The contribution of $\{\rho^*<T_{J_*}\}$ is at most $MCe^{-\gamma M/(2A_*)}$, since $T_{J_*}<2A_*M$, while that of $\{\rho^*\ge T_0\}$ is at most $\E\nu_Y(4B/M^2)\le4B\bar c$.

(ii) Let $I_j=[\theta-4B/T_{j+1},\theta+4B/T_{j+1}]$, of length $16B/T_j$, and let $N_j$ be the number of heights in $I_j$, so that $\E N_j\le2^{j+4}B\bar c/M$. The weighted estimate in Lemma~\ref{lem:inf} gives $\E[N_j\mathbf 1_{\{\rho^*<T_j\}}]\le Ce^{-\gamma2^j}\E N_j$, and the final case contributes at most $MCe^{-\gamma M/(2A_*)}$; the sum is $O(1/M)$. The same decomposition gives $\E\min(1,1/\rho^*)\le1/T_0+\sum_j\P(\rho^*<T_j)/T_{j+1}+\P(\rho^*<T_{J_*})=O(M^{-2})$.

(iii) By Lemma~\ref{lem:boule}(iii), $(P_a,P_i)$ can cut the cell only if $|\langle w,P_a\rangle-h_i|<4B/\rho^*$, which gives the first bound by (ii). The third bound follows by taking $P_a=P_0$ and conditioning on $P_0$. The second follows from $\P(|h_0-\langle w,P_b\rangle|<4B/\rho^*)\le\E\min(1,8B\bar c/\rho^*)$ and (ii).
\end{proof}

\begin{remark}\label{rem:R}
If $Y'=Y\cup\{P_0\}$, the sum over $P\in Y'$ of the number of $P'\in Y'\setminus\{P\}$ such that $(P,P')$ cuts $D_{Y'\setminus\{P\}}(w)$ counts the relocations of the cell containing $w$: each point can be moved to as many positions in the ranking as there are chords cutting the cell determined by the other points. By exchangeability, its expectation is $R(M)$.
\end{remark}

\begin{proposition}[relocations and facets]\label{prop:reloc-facettes}
For every $M\ge1$, $\E\binom{\kappa}2\le C/M^2$ and $0\le R(M)-2S(M+1)\le C/M$.
\end{proposition}

\begin{proof}
Let $X=\{P_0,\ldots,P_M\}$. For $P\in X$, let $\kappa_P$ be the number of $P'\in X\setminus\{P\}$ such that $(P,P')$ cuts $D_{X\setminus\{P\}}(w)$, and let $b_P$ be the number of facets of $D_X(w)$ supported by such a great sphere. By (A0), each facet is supported by a unique great sphere, defined by two points, and is counted for each of those two points: $\sum_Pb_P=2s(D_X(w))$.

Fix $P$ and write the ranking of the other points in $D=D_{X\setminus\{P\}}(w)$ as $x_1\succ\cdots\succ x_M$. The sets $A_i=\{r\in D:x_i\succ P\}$ are nested, with $A_0=D$ and $A_{M+1}=\varnothing$. If $q_P$ is the number of $x_i$ that precede $P$ at $w$, then the cell $D_X(w)$ is the slice $A_{q_P}\setminus\overline{A_{q_P+1}}$, whose new facets can only be supported by the great spheres through $P$ and $x_{q_P}$ or $x_{q_P+1}$. Such a great sphere intersects $D$ exactly when $A_i$ is a nonempty proper subset of $D$; by nestedness, if such a subset exists, one of $A_{q_P},A_{q_P+1}$ is such a subset, and its boundary remains as a facet (Lemma~\ref{lem:cordes}). Thus $b_P=0$ if $\kappa_P=0$, and $1\le b_P\le\min(2,\kappa_P)$ otherwise, so $0\le\kappa_P-b_P\le\binom{\kappa_P}2$.

For $P=P_0$ and $Y=X\setminus\{P_0\}$, set $\rho=\rho^*(Y)$ and $\omega=\min(2B,4B/\rho)$. By Lemma~\ref{lem:boule}(iii), two indices $i,j$ can both contribute to $\kappa_{P_0}$ only if $|h_0-h_i|\le\omega$ and $|h_0-h_j|\le\omega$, which requires $|h_i-h_j|<2\omega$ and places $h_0$ in an interval of length at most $2\omega$. Since $h_0$ is independent of $Y$ and has density at most $\bar c$, we obtain $\E[\binom{\kappa_{P_0}}2\mid Y]\le2\bar c\omega\,\nu_Y(2\omega)$. We estimate $\E[\omega\nu_Y(2\omega)]$ by the decomposition in Proposition~\ref{prop:pointfixe}: the range $\{\rho\ge T_0\}$ contributes $\frac{4B}{M^2}\E\nu_Y(8B/M^2)=O(M^{-2})$; the range $\{T_{j+1}\le\rho<T_j\}$ contributes at most $CM^{-2}4^je^{-\gamma2^{j-1}}$, by Cauchy--Schwarz,~\eqref{eq:nu}, and Lemma~\ref{lem:inf}; the range $\{\rho<T_{J_*}\}$ contributes at most $CM^2e^{-\gamma M/(2A_*)}$. Hence $\E\binom\kappa2=O(M^{-2})$, and summing over $P\in X$ by exchangeability yields $0\le R(M)-2S(M+1)\le(M+1)\E\binom\kappa2\le C/M$.
\end{proof}

\paragraph{The spherical model.}
For $y$ uniform on $\Sd$ and $z\in\Sd$, we have $y^\perp=\sqrt{1-h^2}\,u$, where $h=\langle z,y\rangle$ and $u$ are independent, $u$ is uniform on the unit sphere of $z^\perp$, and $h$ has density $\phi_d=c_d(1-h^2)^{(d-2)/2}$, bounded above by $c_d$ and below by $a_d=c_d(3/4)^{(d-2)/2}$ on $[-1/2,1/2]$.

\begin{lemma}\label{lem:sphereA}
The uniform distribution on $\Sd$ and every $w=z\in\Sd$ satisfy (A), with $B=1$, $\bar c=c_d$, $J=[-1/2,1/2]$, $a=a_d$, $\ell_1=4/5$, $\tau_0=1/20$, and some $\beta=\beta_d>0$. With this notation, $S(M)=S_d(M)$ and $R(M)=R_d(M)$.
\end{lemma}

\begin{proof}
(A0) through (A2) are immediate. For (A3), let $h,h'\in J$ with $|h-h'|\le1/20$, and let $u,u'$ be independent and uniform. We have $P'^\perp-P^\perp=\sqrt{1-h'^2}\,(u'-u)+(\sqrt{1-h'^2}-\sqrt{1-h^2})\,u$, and the second term has norm at most $|h'-h|/\sqrt3\le1/(20\sqrt3)$. On the event that $|u'-u|\ge1$ and the direction of $u'-u$ is within angular distance $\pi/24$ of the centre of $\mathcal C$, the first term has norm at least $\sqrt3/2$, the angular deviation caused by the second term is at most $\arcsin(1/30)<\pi/24$, and the total norm is at least $4/5$. Since the direction of $u'-u$ is uniform and independent of its norm, this event has probability $\beta_d>0$, independently of $\mathcal C$.
\end{proof}

\section{Poisson limit in the spherical model}\label{sec:limite}
%======================================================================

Let $\sigma$ denote the uniform probability measure on $\mathbb S^{d-1}$, and write $x=\varrho u$ ($\varrho>0$, $u\in\mathbb S^{d-1}$) for the polar coordinates in $\R^d$. Let $u,u'$ be independent and uniform on $\mathbb S^{d-1}$, and set
\[
\kappa_d=\E|u'-u|\int_{-1}^{1}\phi_d(h)^2\sqrt{1-h^2}\,dh .
\]
Let $\Pi$ be a Poisson point process on $\R^d\setminus\{0\}$ with intensity measure $\mu(d\varrho\,du)=\kappa_d\,\varrho^{-2}d\varrho\,\sigma(du)$, that is, with density proportional to $\|x\|^{-d-1}$.

\begin{lemma}\label{lem:Pi}
Almost surely, $\Pi$ has finitely many points outside every ball $B(0,\varepsilon)$, no $d+1$ of its points lie in an affine hyperplane, and $\conv\Pi$ is a polytope containing $0$ in its interior. Moreover,
\[
\E f_0(\conv\Pi)=F_d .
\]
\end{lemma}

\begin{proof}
We have $\mu(\{\varrho>\varepsilon\})=\kappa_d/\varepsilon<\infty$. General position follows because $\mu$ has a density. For each cap $\Theta_j$, almost surely $\Pi$ has points whose directions lie in $\Theta_j$ (infinitely many near the origin, since $\mu(\{\varrho>t,u\in\Theta_j\})\to\infty$ as $t\to0$); hence $\rho^*(\Pi\cap\{\varrho>\varepsilon\})>0$ for sufficiently small $\varepsilon$, and Lemma~\ref{lem:boule} shows that $\conv(\Pi\cap\{\varrho>\varepsilon\})$ contains a ball centred at $0$. It is a polytope, and the points of $\Pi$ inside this ball do not change its convex hull. If $\Pi_1$ is the Poisson process with intensity $\|x\|^{-d-1}dx$, then $\lambda\Pi_1$ is a Poisson process with intensity $\lambda\|x\|^{-d-1}dx$; choose $\lambda$ so that $\lambda\Pi_1$ has the same law as $\Pi$. Since the number of vertices is invariant under homotheties, $\E f_0(\conv\Pi)=\E f_0(\conv\Pi_1)$. Finally, up to a homothety, $\conv\Pi_1$ has the law of the polar $Z_d^\circ$ of the zero cell~\cite[Thm.~1.23]{KTZ20}; see also~\cite[§1.3]{Kab23}. Polarity exchanges vertices and facets, hence $\E f_0(\conv\Pi_1)=\E f_{d-1}(Z_d)$.
\end{proof}

For $M\ge2$, consider the finite point processes
\[
\Xi_M=\sum_{k=1}^{M-1}\delta_{g_k/M^2},
\qquad
\Xi'_M=\sum_{1\le i<j\le M}\delta_{F_{ij}},\quad
F_{ij}=\frac{y_{\mathrm{bas}}^\perp-y_{\mathrm{haut}}^\perp}{M^2\,|h_i-h_j|},
\]
where “high” and “low” denote the one of the two points $y_i,y_j$ with the larger and smaller height, respectively. A consecutive pair $(y_k,y_{k+1})$ yields $F=g_k/M^2$, so that $\Xi_M\le\Xi'_M$. Since $|y^\perp-y'^\perp|\le2$, a point of norm $>\varepsilon$ in $\Xi'_M$ comes from a pair of heights at distance at most $2/(\varepsilon M^2)$.

Equip $E=(0,\infty]\times\mathbb S^{d-1}$ with the product topology; identify a point $\varrho u$ of $\R^d\setminus\{0\}$ with the point $(\varrho,u)$ of $E$, so that the relatively compact subsets of $E$ are those that avoid a neighbourhood of $\varrho=0$. Extend $\mu$ to $E$ by setting $\mu(\{\varrho=\infty\})=0$. Let $\mathcal T$ be the class of finite unions of sets of the form $\{(\varrho,u):\ a<\varrho<b,\ u\in\Theta\}$, where $0<a<b\le\infty$ (with the point $\varrho=\infty$ included when $b=\infty$) and $\Theta$ is an open subset of $\mathbb S^{d-1}$ whose boundary is $\sigma$-null. The elements of $\mathcal T$ are relatively compact open subsets of $E$ with $\mu$-null boundary; the class $\mathcal T$ is closed under finite unions and intersections; and every compact $K\subset E$ contained in an open set $G$ is contained in an element of $\mathcal T$ that is itself contained in $G$, by covering $K$ with finitely many such sets.

\begin{lemma}[intensity and void probability]\label{lem:intensite}
Let $a>0$, and let $B\subset\{\varrho>a\}$ be a Borel subset of $E$ such that $\mu(\partial B)=0$. Then
\[
\E\Xi'_M(B)\to\mu(B),\qquad \P(\Xi'_M(B)=0)\to e^{-\mu(B)},\qquad \E\big[(\Xi'_M-\Xi_M)(B)\big]\le\frac{C_d}{a^2M}.
\]
Consequently, $\E\Xi_M(B)\to\mu(B)$ and $\P(\Xi_M(B)=0)\to e^{-\mu(B)}$.
\end{lemma}

\begin{proof}
We have $\E\Xi'_M(B)=M(M-1)\,\P(h_1>h_2,\ F_{12}\in B)$. Write $h_2=h_1-\delta/M^2$ and $\Delta=\sqrt{1-h_2^2}\,u_2-\sqrt{1-h_1^2}\,u_1$, so that $F_{12}=\Delta/\delta$. Then
\[
M^2\,\P(h_1>h_2,\ F_{12}\in B)=\int_{-1}^1\phi_d(h)\int_0^{\infty}\phi_d\Big(h-\frac\delta{M^2}\Big)\mathbf 1_{\{h-\delta/M^2>-1\}}\,\P\big(\Delta/\delta\in B\big)\,d\delta\,dh .
\]
Since $|\Delta|\le2$ and $B\subset\{\varrho>a\}$, the integrand vanishes for $\delta\ge2/a$ and is bounded above by $c_d\phi_d(h)$. As $M\to\infty$, $\phi_d(h-\delta/M^2)\to\phi_d(h)$ for $h\in(-1,1)$, and $\Delta\to\Delta_0=\sqrt{1-h^2}\,(u_2-u_1)$. Write $\Delta_0=|\Delta_0|\,w$. For fixed $h,u_1,u_2$, the change of variables $\varrho=|\Delta_0|/\delta$ gives $\int_0^\infty\mathbf 1_{\{\Delta_0/\delta\in A\}}d\delta=|\Delta_0|\int_0^\infty\mathbf 1_{\{(\varrho,w)\in A\}}\varrho^{-2}d\varrho$ for every Borel set $A$. Applied to $A=\partial B$, this identity shows, after integration, that the set of $(h,\delta,u_1,u_2)$ such that $\Delta_0/\delta\in\partial B$ is null, since $\mu(\partial B)=0$; thus the indicator converges almost everywhere. By dominated convergence, and then using the same identity with $A=B$, the limit is
\[
\begin{aligned}
&\int_{-1}^1\phi_d(h)^2\sqrt{1-h^2}\,dh\ \E\Big[|u_2-u_1|\int_0^\infty\mathbf 1_{\{(\varrho,w)\in B\}}\varrho^{-2}d\varrho\Big]\\
&\qquad=\kappa_d\int\!\!\int\mathbf 1_B(\varrho,w)\,\varrho^{-2}d\varrho\,\sigma(dw)=\mu(B),
\end{aligned}
\]
since the direction $w$ of $u_2-u_1$ is uniform and independent of its norm. Since $M(M-1)/M^2\to1$, we obtain $\E\Xi'_M(B)\to\mu(B)$.

For the void probability, let $W=\Xi'_M(B)=\sum_{i<j}I_{ij}$, where $I_{ij}=\mathbf 1_{\{F_{ij}\in B\}}$. These indicators have a dependency graph: $I_{ij}$ and $I_{kl}$ are independent whenever $\{i,j\}\cap\{k,l\}=\varnothing$. Theorem~1 of Arratia, Goldstein, and Gordon~\cite{AGG89}, with the neighbourhood of $\{i,j\}$ consisting of the pairs that intersect it, yields
\[
d_{TV}\big(W,\mathrm{Po}(\E W)\big)\le2\Big(\sum_\alpha\sum_{\beta\cap\alpha\ne\varnothing}p_\alpha p_\beta+\sum_\alpha\sum_{\beta\cap\alpha\ne\varnothing,\beta\ne\alpha}\E I_\alpha I_\beta\Big).
\]
We have $p_\alpha\le\P(|h_i-h_j|\le2/(aM^2))\le4c_d/(aM^2)$, and, for two pairs sharing an index, $\E I_{ij}I_{ik}\le(4c_d/(aM^2))^2$. There are at most $M^2$ pairs $\alpha$ and, for each of them, at most $2M$ pairs $\beta$. The resulting upper bound is $O_d(a^{-2}M^{-1})$. Since $\E W\to\mu(B)$, we get $\P(W=0)\to e^{-\mu(B)}$.

Finally, a non-consecutive pair $\{i,j\}$ counted by $\Xi'_M(B)$ has heights at distance at most $2/(aM^2)$, with a third height between them. The expected number of such triples is at most $M^3(4c_d/(aM^2))^2$. Since $0\le\Xi'_M(B)-\Xi_M(B)$, we also have $|\P(\Xi_M(B)=0)-\P(\Xi'_M(B)=0)|\le\E[(\Xi'_M-\Xi_M)(B)]$, which gives the remaining assertions.
\end{proof}

\begin{proposition}\label{prop:cvloi}
The point process $\Xi_M$, viewed as a point process on $E$, converges in distribution to $\Pi$ in the vague topology.
\end{proposition}

\begin{proof}
The process $\Pi$ is simple and assigns no mass to $\{\varrho=\infty\}$. For every $B\in\mathcal T$, Lemma~\ref{lem:intensite} gives $\E\Xi_M(B)\to\E\Pi(B)$ and $\P(\Xi_M(B)=0)\to\P(\Pi(B)=0)$. Kallenberg’s theorem, in the form of~\cite[Prop.~3.22]{Res87}, applies to the class $\mathcal T$ of relatively compact open sets described above and yields the conclusion.
\end{proof}

\begin{theorem}\label{thm:limite-S}
$\lim_{M\to\infty}S_d(M)=F_d$.
\end{theorem}

\begin{proof}
Fix $\varepsilon\in(0,1)$. For a finite simple point measure $\xi$ on $\R^d\setminus\{0\}$, let $\Phi_\varepsilon(\xi)$ denote the number of vertices of the convex hull of the atoms of $\xi$ with norm $>\varepsilon$ (and $0$ if there are none). Set $\mathcal G_M=\{\rho^*(\{g_k\})\ge2\varepsilon M^2\}$.

\emph{Step 1: identity on the good event.} On $\mathcal G_M$, Lemma~\ref{lem:polaire} gives $s(D_Y(z))=f_0(\conv\{g_k\})$, and Lemma~\ref{lem:boule} gives $\conv\{g_k\}\supseteq B(0,\varepsilon M^2)$, with the points realizing $\rho^*$ having norm at least $2\varepsilon M^2$. After division by $M^2$, the points of norm $<\varepsilon$ lie in the interior of the convex hull of the points of norm $>\varepsilon$; they are not vertices and do not change this convex hull. Since the heights are distinct and the distribution is absolutely continuous, almost surely no $g_k$ has norm exactly $\varepsilon M^2$. Thus $s(D_Y(z))=\Phi_\varepsilon(\Xi_M)$ on $\mathcal G_M$, and
\[
S_d(M)=\E\Phi_\varepsilon(\Xi_M)-\E\big[\Phi_\varepsilon(\Xi_M)\mathbf 1_{\mathcal G_M^c}\big]+\E\big[s(D_Y(z))\mathbf 1_{\mathcal G_M^c}\big].
\]

\emph{Step 2: the bad event.} For $M\ge A_*/(2\varepsilon)$, we have $2\varepsilon M^2\ge A_*M$, and Lemma~\ref{lem:inf} gives $\P(\mathcal G_M^c)\le C_de^{-\gamma/(2\varepsilon)}$. Since $\Phi_\varepsilon(\Xi_M)\le\Xi_M(\{\varrho>\varepsilon\})\le\nu_Y(2/(\varepsilon M^2))$, inequality~\eqref{eq:nu} and Cauchy--Schwarz yield
\[
\E\big[\Phi_\varepsilon(\Xi_M)\mathbf 1_{\mathcal G_M^c}\big]\le C_d\,\varepsilon^{-1}e^{-\gamma/(4\varepsilon)}.
\]
Let $j_\varepsilon$ be the largest integer such that $T_{j_\varepsilon}=2^{-j_\varepsilon}M^2\ge2\varepsilon M^2$; then $\mathcal G_M^c\subseteq\{\rho^*<T_{j_\varepsilon}\}$ and $j_\varepsilon\ge\log_2(1/(4\varepsilon))$. Proposition~\ref{prop:pointfixe}(i) gives
\[
\E\big[s(D_Y(z))\mathbf 1_{\mathcal G_M^c}\big]\le\eta_d(\varepsilon)+CMe^{-\gamma M/(2A_*)},\qquad \eta_d(\varepsilon)=C\sum_{j\ge\log_2(1/(4\varepsilon))}2^je^{-\gamma2^{j-1}}\xrightarrow[\varepsilon\to0]{}0 .
\]

\emph{Step 3: letting $M\to\infty$ with $\varepsilon$ fixed.} Almost surely, $\Pi$ has no point on the sphere $\{\varrho=\varepsilon\}$, and its points of norm $>\varepsilon$ are finite in number and in general position (Lemma~\ref{lem:Pi}). If point measures $\xi_M$ converge vaguely on $E$ to such a realization $\xi$, their atoms in the compact set $\{\varrho\ge\varepsilon\}$ are, for all sufficiently large $M$, in bijection with those of $\xi$ and converge to them. The number of vertices of the convex hull of a finite set of points in general position is locally constant: in general position, the facets are simplices and every point that is not a vertex lies in the interior of the convex hull; the conditions “is a vertex” and “lies in the interior” are open. Hence $\Phi_\varepsilon$ is continuous at almost every realization of $\Pi$, and Proposition~\ref{prop:cvloi} gives $\Phi_\varepsilon(\Xi_M)\to\Phi_\varepsilon(\Pi)$ in distribution. Since $\E\Phi_\varepsilon(\Xi_M)^2\le\E\nu_Y(2/(\varepsilon M^2))^2\le C_d(\varepsilon^{-1}+\varepsilon^{-2})$ uniformly in $M$, the sequence is uniformly integrable and $\E\Phi_\varepsilon(\Xi_M)\to\E\Phi_\varepsilon(\Pi)$.

\emph{Step 4: letting $\varepsilon\to0$.} Let $\mathcal H_\varepsilon=\{\rho^*(\Pi\cap\{\varrho>2\varepsilon\})\ge2\varepsilon\}$, that is, every cap $\Theta_j$ contains the direction of a point of $\Pi$ with norm at least $2\varepsilon$. On $\mathcal H_\varepsilon$, as in Step~1, $\Phi_\varepsilon(\Pi)=f_0(\conv\Pi)$. The number of points of $\Pi$ with direction in $\Theta_j$ and norm at least $2\varepsilon$ has a Poisson distribution with parameter $\kappa_d\sigma(\Theta_j)/(2\varepsilon)$, hence $\P(\mathcal H_\varepsilon^c)\le N_de^{-\kappa_d\min_j\sigma(\Theta_j)/(2\varepsilon)}$. Consequently
\[
\big|\E\Phi_\varepsilon(\Pi)-F_d\big|\le\E\big[\Pi(\{\varrho>\varepsilon\})\mathbf 1_{\mathcal H_\varepsilon^c}\big]+\E\big[f_0(\conv\Pi)\mathbf 1_{\mathcal H_\varepsilon^c}\big].
\]
The first term is at most $(\kappa_d/\varepsilon+\kappa_d^2/\varepsilon^2)^{1/2}\P(\mathcal H_\varepsilon^c)^{1/2}\to0$. The second tends to $0$ by dominated convergence, since $f_0(\conv\Pi)$ is integrable (Lemma~\ref{lem:Pi}) and $\mathbf 1_{\mathcal H_\varepsilon^c}\to0$ almost surely; the events $\mathcal H_\varepsilon$ increase to an event of probability one as $\varepsilon\downarrow0$.

\emph{Conclusion.} Steps~1 to~3 give $\limsup_M|S_d(M)-F_d|\le|\E\Phi_\varepsilon(\Pi)-F_d|+C_d\varepsilon^{-1}e^{-\gamma/(4\varepsilon)}+\eta_d(\varepsilon)$ for every $\varepsilon$, and Step~4 shows that the upper bound tends to $0$ as $\varepsilon\downarrow0$.
\end{proof}

\begin{proof}[Proof of Theorem~\ref{thm:limite}]
The convergence of $S_d(M)$ is Theorem~\ref{thm:limite-S}. By Proposition~\ref{prop:reloc-facettes}, $|R_d(M)-2S_d(M+1)|\le C_d/M$, hence $R_d(M)\to2F_d$, and $R_d\ge\lim_MR_d(M)=2F_d$.
\end{proof}

\section{Upper bound in the spherical model}\label{sec:selection}
%======================================================================

\subsection{Local selection of vertices}

Let $e$ be a uniformly random point of $\Sd$. Write $U_\pm=\{r\in\Sd:\pm\langle e,r\rangle>0\}$ and $\Sigma_e=\{r\in\Sd:\langle e,r\rangle=0\}$. The gnomonic projection centred at $\pm e$ maps $U_\pm$ onto $\R^d$ and the great spheres onto affine hyperplanes; equip each of these two charts with a linear form $\psi_\pm$ whose direction is uniform. The variables $e,\psi_+,\psi_-$ are mutually independent and independent of the objects, and the rule below depends on the objects only through their positions, never through their labels. Since $\cA_O$ has finitely many vertices and edges, almost surely:
\begin{enumerate}[label=(G\arabic*),nosep]
\item $\Sigma_e$ contains no vertex of $\cA_O$;
\item in each chart, $\psi_\pm$ is constant on no edge, bounded or unbounded, of the image arrangement of $\cA_O$.
\end{enumerate}
Let $\mathcal E$ be the set of fine cells that intersect $\Sigma_e$.

\begin{lemma}\label{lem:equateur}
Under (G1), every fine cell $c\notin\mathcal E$ satisfies $\overline c\subset U_+$ or $\overline c\subset U_-$.
\end{lemma}

\begin{proof}
The cell $c$ is connected and does not intersect $\Sigma_e$; assume $c\subset U_+$, so that $\langle e,\cdot\rangle\ge0$ on $\overline c$. Let $K\subset\R^{d+1}$ be the closed cone generated by $\overline c$: it is the closure of a region of the associated essential central arrangement, and hence is a pointed polyhedral cone (proof of Lemma~\ref{lem:structure}(iii)). If $\overline c$ intersected $\Sigma_e$, the hyperplane $e^\perp$ would support $K$, and $K\cap e^\perp$ would be a nonzero face of $K$. Every nonzero face of a pointed polyhedral cone contains an extreme ray, and an extreme ray of $K$ is the intersection of $K$ with $d$ linearly independent bisectors, hence is generated by a vertex of $\cA_O$. That vertex would belong to $\Sigma_e$, contrary to (G1).
\end{proof}

\begin{lemma}[local selection]\label{lem:selection}
Assume $n\ge2d$. Almost surely, there exists a map $c\mapsto v(c)$, defined on the fine cells outside $\mathcal E$ and taking values in $V$, with $v(c)\in\overline c$, and integers $\tilde n_v$ ($v\in V$) such that:
\begin{enumerate}[label=(\roman*),nosep]
\item $\#\{c\notin\mathcal E:\ v(c)=v\}\le\tilde n_v$ for every $v$;
\item $\tilde n_v$ is a function of the positions of the objects in $Q_v$ and of $(e,\psi_+,\psi_-)$;
\item $\sum_{v\in V}\tilde n_v\le q+|\mathcal E|$ ;
\item $|\mathcal E|\le q\,\varepsilon_n$, where $\varepsilon_n=\frac2q\sum_{i=0}^{d-1}\binom{N-1}{i}$ with $N=\binom n2$; we have $\varepsilon_n=O_d(n^{-2})$, and $\varepsilon_n$ depends only on $n$ and $d$.
\end{enumerate}
\end{lemma}

\begin{proof}
Let $c\notin\mathcal E$, say $\overline c\subset U_+$ (Lemma~\ref{lem:equateur}). In the chart, $\overline c$ is a compact convex polytope. The set of points where $\psi_+$ attains its minimum on it is a face; by (G2), this face contains no edge, so it is a vertex of the polytope and hence a vertex of $\cA_O$. Denote it by $v(c)$.

For $v\in V\cap U_\pm$, call the regions in the chart of the arrangement of hyperplanes through $v$ the \emph{local cells} at $v$; these are cones with apex $v$. Let $\tilde n_v$ be the number of local cells $C$ at $v$ such that $\psi_\pm\ge\psi_\pm(v)$ throughout $C$. By Lemma~\ref{lem:structure}(ii), the hyperplanes through $v$ are the $H_{xy}$ with $x,y$ in the same block, and $v$ itself is a function of the positions of the objects in $Q_v$; this gives (ii).

There is a neighbourhood $U$ of $v$ that intersects no bisector not passing through $v$. Thus every fine cell $c$ with $v\in\overline c$ satisfies $c\cap U=C\cap U$ for a unique local cell $C=C(c,v)$, and distinct fine cells give distinct local cells. If $v=v(c)$, then $\psi_+\ge\psi_+(v)$ on $c\cap U$, and hence on the cone $C(c,v)$; this proves (i).

For (iii), consider a pair $(v,C)$ counted in $\sum_v\tilde n_v$, with $v\in U_\pm$, and let $c$ be the fine cell such that $C=C(c,v)$. The point $v$ is a local minimum of $\psi_\pm$ on the convex set $\overline c\cap U_\pm$ in the chart, hence a global minimum, and by (G2) the set of minimizers is exactly $\{v\}$. Thus the pair $(v,C)$ is determined by the pair $(c,\pm)$. If $c\notin\mathcal E$, only the sign for which $\overline c\subset U_\pm$ is possible; if $c\in\mathcal E$, both signs are possible. Therefore $\sum_v\tilde n_v\le(q-|\mathcal E|)+2|\mathcal E|$.

Finally, the cells in $\mathcal E$ inject into the cells of the arrangement induced on $\Sigma_e\simeq\mathbb S^{d-1}$ by at most $N$ great subspheres, whose number is at most $2\sum_{i<d}\binom{N-1}i$. Since $q\ge|V|/2$ is at least the number of families of $d$ disjoint pairs, namely $n!/(2^dd!(n-2d)!)$, we obtain $\varepsilon_n=O_d(n^{-2})$.
\end{proof}

\subsection{Proof of Theorem~\ref{thm:main}}\label{sec:preuve}

For $m\ge1$, set $R_d^{(\ge m)}=\sup_{M\ge m}R_d(M)\le R_d$. By Theorem~\ref{thm:limite}, $R_d^{(\ge m)}\to2F_d$ as $m\to\infty$.

\begin{proposition}\label{prop:muk}
For $2d<k<n$, with $M=k-2d$,
\[
\E[\mu_k]\ \le\ (1+\varepsilon_n)\Big(\frac{R_d^{(\ge M)}}{M+1}+\frac{2dC_d}{M^2}+\frac{2d}n\big(C_d+2d\big)\Big)+\varepsilon_n\,k .
\]
\end{proposition}

\begin{proof}
By exchangeability of the objects and independence of the insertion order, we may assume $S=\{x_1,\dots,x_k\}$ and $o=x_{k+1}$. The cell $c$ is uniform among the $q$ fine cells, and $q$ depends only on $n$ and $d$ (Lemma~\ref{lem:structure}(iv)). Thus $\E[\mu_k]=\frac1q\E\sum_c\#\{x\in S:H_{ox}\cap D_S(c)\ne\varnothing\}$, and the cells in $\mathcal E$ contribute at most $\varepsilon_nk$ (Lemma~\ref{lem:selection}(iv)).

\emph{Indexing by labels.} Let $\mathfrak F$ be the set of families $\cB$ of pairwise disjoint subsets of $\{1,\dots,n\}$, each of cardinality at least $2$, with $k(\cB)=d$, and set $Q_\cB=\bigcup\cB$; this is a deterministic set of labels of cardinality at most $2d$. By Lemma~\ref{lem:structure}(i), each $\cB\in\mathfrak F$ defines two antipodal vertices, denoted $v^\pm_\cB$, with $v^\pm_\cB\in U_\pm$ by (G1), which are functions of $(x_i)_{i\in Q_\cB}$ and $e$; every vertex is obtained in this way from a unique family, and $Q_{v^\pm_\cB}=\{x_i:i\in Q_\cB\}$. Let $\mathcal G_\cB$ be the sigma-field generated by $(x_i)_{i\in Q_\cB}$ and $(e,\psi_+,\psi_-)$. By Lemma~\ref{lem:selection}(ii), $\tilde n_{v^\pm_\cB}$ is $\mathcal G_\cB$-measurable, and the $(x_i)_{i\notin Q_\cB}$ are i.i.d. uniform and independent of $\mathcal G_\cB$.

\emph{Reduction to a vertex.} Let $c\notin\mathcal E$ and let $v=v(c)=v^\pm_\cB$. Set $Y_v=\{x_i:\ i\le k,\ i\notin Q_\cB\}$, whose cardinality is $M_\cB\ge M$. No bisector of $\cA_{Y_v}$ passes through $v$ (Lemma~\ref{lem:structure}(ii)); since $v\in\overline c$, we have $c\subseteq D_{Y_v}(v)$, and hence $D_S(c)\subseteq D_{Y_v}(v)$, so that
\[
\#\{x\in S:\ H_{ox}\cap D_S(c)\ne\varnothing\}\le F_v,
\]
where $F_v$ is the sum of $F_v^{(1)}=\#\{x\in Y_v:\ H_{ox}\cap D_{Y_v}(v)\ne\varnothing\}$ and $F_v^{(2)}=\#\{x\in S\cap Q_v:\ H_{ox}\cap D_{Y_v}(v)\ne\varnothing\}$. By Lemma~\ref{lem:selection}(i),
\[
\sum_{c\notin\mathcal E}\#\{x\in S:\ H_{ox}\cap D_S(c)\ne\varnothing\}\le\sum_{\cB\in\mathfrak F}\sum_\pm\tilde n_{v^\pm_\cB}F_{v^\pm_\cB}.
\]

\emph{Conditional expectation.} Fix $\cB$ and a sign, and write $v=v^\pm_\cB$.
\begin{itemize}[nosep]
\item If $k+1\notin Q_\cB$: conditional on $\mathcal G_\cB$, the point $v$ is fixed, $Y_v$ consists of $M_\cB$ i.i.d. uniform points, $o$ is uniform and independent of $Y_v$, and the points of $S\cap Q_v$, at most $2d$ of them, are fixed. Proposition~\ref{prop:pointfixe}, applied with $z=v$, gives $\E[F_v^{(1)}\mid\mathcal G_\cB]=R_d(M_\cB)/(M_\cB+1)\le R_d^{(\ge M)}/(M+1)$ and $\E[F_v^{(2)}\mid\mathcal G_\cB]\le2dC_d/M^2$.
\item If $k+1\in Q_\cB$: $o$ is $\mathcal G_\cB$-measurable, and Proposition~\ref{prop:pointfixe} gives $\E[F_v^{(1)}\mid\mathcal G_\cB]\le C_d/M$, while $F_v^{(2)}\le2d$.
\end{itemize}
Since $\tilde n_v$ is $\mathcal G_\cB$-measurable, $\E[\tilde n_vF_v]=\E\big[\tilde n_v\,\E[F_v\mid\mathcal G_\cB]\big]$.

\emph{Exchangeability.} The law of $(x_1,\dots,x_n,e,\psi_+,\psi_-)$ is invariant under permutations of the labels, and the selection rule does not use the labels. Hence the quantity $a_i=\E\sum_{\cB,\pm}\tilde n_{v^\pm_\cB}\mathbf 1_{\{i\in Q_\cB\}}$ does not depend on $i$, and
\[
a_{k+1}=\frac1n\sum_{i=1}^na_i=\frac1n\E\sum_{\cB,\pm}\tilde n_{v^\pm_\cB}|Q_\cB|\le\frac{2d}n\E\sum_v\tilde n_v\le\frac{2d}n\,q(1+\varepsilon_n),
\]
by Lemma~\ref{lem:selection}(iii) and~(iv). Combining the bounds, and using $\E\sum_v\tilde n_v\le q(1+\varepsilon_n)$ for the families with $k+1\notin Q_\cB$, gives the claimed bound.
\end{proof}

\begin{proof}[Proof of Theorem~\ref{thm:main}]
By Lemmas~\ref{lem:pg} and~\ref{lem:muk}, $\E[M_n]\le\sum_{k<n}\E[\mu_k]$. For $k\le2d$, we have $\mu_k\le k$. For $k>2d$, apply Proposition~\ref{prop:muk}. The terms other than the first contribute $O_d(1)$ after summation: $\sum_kM^{-2}=O(1)$, $\sum_k\frac{2d}n=O(d)$, $\varepsilon_n\sum_kk\le\varepsilon_nn^2=O_d(1)$, and $\varepsilon_nR_d\ln n=o(1)$ by Lemma~\ref{lem:selection}(iv). It remains to bound
\[
\Sigma_n=\sum_{k=2d+1}^{n-1}\frac{R_d^{(\ge k-2d)}}{k-2d+1}.
\]
(i) Since $R_d^{(\ge m)}\le R_d$ and $\sum_{k=2d+1}^{n-1}\frac1{k-2d+1}\le\ln n$, we have $\Sigma_n\le R_d\ln n$, and hence $\E[M_n]\le R_d(1+\ln n)+K_d$; moreover, $R_d<\infty$ by Proposition~\ref{prop:pointfixe}.
(ii) Let $\eta>0$ and choose $m_\eta$ such that $R_d^{(\ge m)}\le2F_d+\eta$ for $m\ge m_\eta$. Splitting the sum into the ranges $k-2d<m_\eta$ and $k-2d\ge m_\eta$, we obtain $\Sigma_n\le R_d(1+\ln m_\eta)+(2F_d+\eta)\ln n$. Thus $\limsup_n\E[M_n]/\ln n\le2F_d+\eta$ for every $\eta>0$.
\end{proof}

\section{Lower bound in the spherical model}\label{sec:equiv}
%======================================================================

\begin{lemma}[number of cells]\label{lem:qm}
For $m\ge d+2$ objects in general position on $\Sd$, the number $q_m$ of cells satisfies
\[
q_m=\frac{2\,(m)_{2d}}{2^d\,d!}+O_d(m^{2d-1}),\qquad (m)_{2d}=m(m-1)\cdots(m-2d+1),
\]
and $q_m$ is increasing in $m$. In particular, for every $\lambda\in(0,1)$, $\liminf_{n\to\infty}\min_{k\le\lambda n}q_{n-k-1}/q_n\ge(1-\lambda)^{2d}$.
\end{lemma}

\begin{proof}
Adding an object refines the arrangement, hence the monotonicity. By Zaslavsky’s theorem, $q_m=\sum_X|\mu(\hat0,X)|$, where the sum runs over the intersection lattice of the associated central arrangement in $\R^{d+1}$. By Lemma~\ref{lem:structure}, its elements are, on the one hand, the subspaces $L(\cB)$ associated with families $\cB$ of rank $k(\cB)\le d$, and, on the other hand, the top element $\hat1=\{0\}$. For $X=L(\cB)$, the elements of $[\hat0,X]$ are the $L(\cB')$ for which every block of $\cB'$ is contained in a block of $\cB$. This interval is isomorphic to the product of the partition lattices $\Pi_{|B|}$, $B\in\cB$, hence $|\mu(\hat0,X)|=\prod_{B\in\cB}(|B|-1)!$. Let $W_r$ be the sum of these values over the elements of rank $r\le d$. A rank-$r$ family uses at most $2r$ labels, with equality only for $r$ disjoint pairs; hence $W_r=O_d(m^{2r})$ and $W_d=A_m+O_d(m^{2d-1})$, where $A_m=(m)_{2d}/(2^dd!)$ is the number of families of $d$ disjoint pairs. In a geometric lattice, $\mu(\hat0,X)$ has sign $(-1)^{\mathrm{rank}\,X}$ and $\sum_{X\le\hat1}\mu(\hat0,X)=0$. It follows that $|\mu(\hat0,\hat1)|=|\sum_{r\le d}(-1)^rW_r|=A_m+O_d(m^{2d-1})$, and then $q_m=\sum_{r\le d}W_r+|\mu(\hat0,\hat1)|=2A_m+O_d(m^{2d-1})$. The final assertion follows from monotonicity and $q_{\lfloor(1-\lambda)n\rfloor-1}/q_n\to(1-\lambda)^{2d}$.
\end{proof}

\begin{remark}
The leading coefficient is twice that of the generic Euclidean case, $Q(n,d)\sim n^{2d}/(2^dd!)$~\cite{JN11}: on the sphere, $r$ and $-r$ induce reversed rankings.
\end{remark}

Let $S=\{\sigma_1,\dots,\sigma_k\}$, $o=\sigma_{k+1}$, and let $T$ be the set of the remaining $n-k-1$ objects. For a fixed $z\in\Sd$, define
\[
\kappa_k=\#\{x\in S:\ H_{ox}\cap D_S(z)\ne\varnothing\},
\]
so that $\E[\kappa_k]=R_d(k)/(k+1)$.

\begin{lemma}[transfer]\label{lem:transfert}
If $n-k-1\ge d+2$, then
\[
\P(\mu_k\ge1)\ \ge\ \frac{q_{n-k-1}}{q_n}\,\P(\kappa_k\ge1).
\]
\end{lemma}

\begin{proof}
For each cell $C$ of $\cA_T$, choose a point $U_C$ uniformly in $C$ with respect to surface measure, and set $\Xi_T=\sum_C\delta_{U_C}$. The measure $\Xi_T$ has exactly $q_{n-k-1}$ atoms, and its law is rotation-invariant, since the objects in $T$ are i.i.d. uniform and the construction commutes with rotations. Its intensity is therefore the uniform measure of total mass $q_{n-k-1}$: $\E\,\Xi_T(B)=q_{n-k-1}\,\mathrm{area}(B)/\omega$ for every Borel set $B$, where $\omega=\mathrm{area}(\Sd)$.

Let $D$ be a cell of $\cA_S$, and let $N_D$ be the number of fine cells of $\cA_O$ contained in $D$. If $U_C\in D$, then the open set $C\cap D$ is nonempty and contains at least one fine cell, and distinct cells of $\cA_T$ yield distinct fine cells; hence $N_D\ge\Xi_T(D)$. Since $T$ is independent of $(S,o)$, $\E[N_D\mid S,o]\ge q_{n-k-1}\,\mathrm{area}(D)/\omega$.

Conditional on $O$, the cell $c$ is uniform among the $q_n$ fine cells, and $\mu_k$ depends only on the cell $D_S(c)$ of $\cA_S$ that contains it. Therefore
\[
\P(\mu_k\ge1)=\frac1{q_n}\E\sum_{D\in\cA_S}N_D\mathbf 1_{\{\mu(D)\ge1\}}\ge\frac{q_{n-k-1}}{q_n}\,\E\int_{\Sd}\mathbf 1_{\{\mu(D_S(z))\ge1\}}\frac{dz}{\omega},
\]
where $\mu(D)$ is the number of chords of $o$ that intersect $D$. By rotation invariance, the integral equals $\P(\kappa_k\ge1)$ for every fixed $z$.
\end{proof}

\begin{proof}[Proof of Theorem~\ref{thm:equiv}]
The upper bound is Theorem~\ref{thm:main}(ii). For the lower bound, the inequality $\mathbf 1_{\{\kappa\ge1\}}\ge\kappa-\binom\kappa2$ and the estimate $\E\binom{\kappa_k}2=O_d(k^{-2})$, established in the proof of Proposition~\ref{prop:reloc-facettes}, give
\[
\P(\kappa_k\ge1)\ge\frac{R_d(k)}{k+1}-\frac{C_d}{k^2}.
\]
Since $R_d(k)\to2F_d$ (Theorem~\ref{thm:limite}), for every $\varepsilon>0$ there exists $k_\varepsilon$ such that $\P(\kappa_k\ge1)\ge(2F_d-\varepsilon)/k$ for $k\ge k_\varepsilon$. By Lemmas~\ref{lem:records} and~\ref{lem:transfert}, $\E[Q_{k+1}]\ge\P(\mu_k\ge1)\ge\frac{q_{n-k-1}}{q_n}\cdot\frac{2F_d-\varepsilon}k$. Fix $\lambda\in(0,1)$ and sum over $k_\varepsilon\le k\le\lambda n$; Lemma~\ref{lem:qm} gives
\[
\liminf_{n\to\infty}\frac{\E[M_n]}{\ln n}\ge(1-\lambda)^{2d}(2F_d-\varepsilon).
\]
Let $\varepsilon$, and then $\lambda$, tend to $0$.
\end{proof}

\begin{corollary}\label{cor:nonlin}
There is no absolute constant $C$ such that, in the spherical model, $\E[M_n]\le C\,d\ln n+K_d$ for all $d\ge2$ and $n$, where $K_d$ depends only on $d$.
\end{corollary}

\begin{proof}
Dividing by $\ln n$ and letting $n$ tend to infinity would yield $2F_d\le Cd$ for every $d$, contradicting $F_d\sim\sqrt{2\pi/3}\,d^{3/2}$~\cite{Kab23}.
\end{proof}

\begin{remark}[uniform reference point on the sphere]
If the reference point is sampled uniformly from $\Sd$, independently of the objects, instead of choosing a uniform cell, the same asymptotic equivalent holds, with a simpler proof. By Lemma~\ref{lem:records}, $\P(\kappa_k\ge1)\le\E[Q_{k+1}]\le\E[\kappa_k]=R_d(k)/(k+1)$, and both bounds are asymptotic to $2F_d/k$. Thus the constant $2F_d$ does not depend on the chosen prior distribution, whether it is a uniform cell or a uniform point.
\end{remark}

%======================================================================
\section{The Euclidean model}\label{sec:eucl}
%======================================================================

\paragraph{Setting.}
Let $d\ge2$, let $K\subset\R^d$ be a convex body, and let $f$ be a density on $K$ such that $\lambda\le f\le\Lambda$ on $K$. After a translation, assume that $B(0,r_K)\subset K\subset B(0,D)$ with $r_K>0$. The objects $x_1,\dots,x_n$ are i.i.d. with density $f$, the bisectors are the hyperplanes $H_{xy}=\{r\in\R^d:|r-x|=|r-y|\}$, and we reuse the notation $\cA_W$, $D_W(\cdot)$, and $s(\cdot)$ from Section~\ref{sec:cadre}. Let $q_n$ be the number of cells of $\cA_O$; conditional on the configuration, the cell $c$ to be identified is uniform among them. The algorithm is that of Section~\ref{sec:algo}, and Lemmas~\ref{lem:adjacent}, \ref{lem:cordes}, \ref{lem:muk}, and~\ref{lem:records} hold in $\R^d$ with the same proofs. For $z\in\R^d$ and $M$ points $Y=\{y_1,\dots,y_M\}$ i.i.d. with density $f$, set $S_f(z,M)=\E\,s(D_Y(z))$; for an additional point $y_0$, let $\kappa_M(z)$ be the number of indices $i\ge1$ such that $H_{y_0y_i}$ intersects $D_Y(z)$, and set $R_f(z,M)=(M+1)\E\kappa_M(z)$. All constants depend only on $d$, $K$, and $f$.

\subsection{General position, number of cells, and representatives}

For a family $\cB$ of pairwise disjoint subsets of $O$, each of cardinality at least $2$, let $E(\cB)$ be the set of points equidistant from the elements of each block, and set $k(\cB)=\sum_B(|B|-1)$. We say that $O$ is in \emph{general position} if $E(\cB)$ is an affine subspace of codimension $k(\cB)$ whenever $k(\cB)\le d$, and is empty whenever $k(\cB)=d+1$.

\begin{lemma}\label{lem:pgE}
Almost surely, $O$ is in general position. For every $z\in\R^d$, the family $\cB(z)$ of equivalence classes of objects at equal distance from $z$ having cardinality at least $2$ then satisfies $k(\cB(z))\le d$ and $|\bigcup\cB(z)|\le2d$; the bisectors passing through $z$ are exactly the $H_{xy}$ with $x,y$ in the same class, and $z\in L_{\cB(z)}:=E(\cB(z))$.
\end{lemma}

\begin{proof}
Choosing a root $b_B$ in each block, $E(\cB)$ is the solution set of $2\langle r,x-b_B\rangle=|x|^2-|b_B|^2$. The required conditions are the non-vanishing of a minor of the system matrix (if $k\le d$) or of the augmented matrix determinant (if $k=d+1$), each a polynomial in the point locations. These polynomials are not identically zero: put all roots at $0$ and the other points at $e_1,\dots,e_k$ (if $k\le d$), or at $e_1,\dots,e_d,-e_1$ (if $k=d+1$, the system then contains both $r_1=\frac12$ and $-r_1=\frac12$). Their zero sets are Lebesgue-null, and the configuration has a density. The second assertion follows: if $k(\cB(z))\ge d+1$, a rank-$(d+1)$ subfamily would have $z$ in its empty solution set.
\end{proof}

\begin{lemma}\label{lem:qE}
For objects in general position (Lemma~\ref{lem:pgE}), $q_n$ depends only on $n$ and $d$, and $q_n=b_n+O_d(n^{2d-1})$.
\end{lemma}

\begin{proof}
By Zaslavsky’s theorem for affine arrangements, $q_n=\sum_X|\mu(\hat0,X)|$, where the sum is over the nonempty affine subspaces obtained as intersections of bisectors. By Lemma~\ref{lem:pgE}, these are the $E(\cB)$ with $k(\cB)\le d$; families of rank $d+1$ give the empty set. As in the proof of Lemma~\ref{lem:qm}, $|\mu(\hat0,E(\cB))|=\prod_B(|B|-1)!$. The rank-$d$ families using $2d$ labels are the $b_n$ families of $d$ disjoint pairs, each with value $1$; the other families contribute $O_d(n^{2d-1})$. We recover the asymptotic equivalent $Q(n,d)\sim n^{2d}/(2^dd!)$ from~\cite{GT77,JN11}.
\end{proof}

Let $b_m=(m)_{2d}/(2^dd!)$ be the number of families of $d$ disjoint pairs among $m$ objects, and let $\nu_f$ be the distribution of the intersection point of the bisectors $H_{X_1X_2},\dots,H_{X_{2d-1}X_{2d}}$, where $X_1,\dots,X_{2d}$ are i.i.d. with density $f$; this point is almost surely unique.

Finally, fix a linear form $\psi$ with uniformly random direction, independent of the objects; almost surely, $\psi$ is constant on no edge of $\cA_O$.

\begin{lemma}[representatives]\label{lem:rep}
Every cell $c$ on which $\psi$ is bounded below attains its minimum at a unique vertex $v(c)$ of $\cA_O$. There are at most $C_dn^{2d-2}$ other cells. Every vertex defined by $d$ disjoint pairs is the minimum of exactly one cell, and, for a uniformly chosen fine cell $c$,
\[
\P\big(v(c)\text{ is defined by }d\text{ disjoint pairs}\big)=\frac{b_n}{q_n}=1-O_d(n^{-1}),
\]
and, conditional on this event, $v(c)$ has distribution $\nu_f$.
In particular, the distribution of the representative $v(c)$ of a uniform cell is within total variation distance $O_d(1/n)$ of $\nu_f$.
\end{lemma}

\begin{proof}
The normals of the bisectors span $\R^d$, so the cells are polyhedra containing no line. A linear form bounded below on such a polyhedron attains its minimum on a face, which must be a vertex since $\psi$ is constant on no edge. A cell on which $\psi$ is not bounded below is unbounded; the number of unbounded cells in an arrangement of $N=\binom n2$ hyperplanes is at most the number of regions of the central arrangement of their linear parts, namely $O(N^{d-1})$. Exactly $d$ independent bisectors pass through a vertex defined by $d$ disjoint pairs (Lemma~\ref{lem:pgE}), and exactly one of the $2^d$ local cones is contained in $\{\psi\ge\psi(v)\}$; the corresponding cell has $v$ as its minimum, and distinct vertices give distinct cells. We thus obtain $b_n$ distinct cells. Conditional on the configuration, a uniform cell is one of them with probability $b_n/q_n$, and is then uniform among them. Its representative is therefore the vertex associated with a uniformly chosen family of $d$ disjoint pairs, whose $2d$ objects are i.i.d. with density $f$: its law is $\nu_f$. The result follows from Lemma~\ref{lem:qE}.
\end{proof}

\subsection{The fixed point, uniformly over its location}\label{sec:relev}

After lifting to a paraboloid, ranking by distance from $r$ becomes ranking by a linear form, reducing the problem to the height model of Section~\ref{sec:pointfixe}. The reference points in $\R^d$, including those tending to infinity, correspond to points on a closed hemisphere, which is compact. Set
\[
\kappa=\frac{256}{r_K},\qquad P(y)=(y,\kappa|y|^2)\in\R^{d+1},\qquad B_*=D+\kappa D^2 ,
\]
so that $|P(y)|\le B_*$ for $y\in K$. Write $\overline H=\{w\in\Sd:w_{d+1}\ge0\}$, $U_+=\{w\in\Sd:w_{d+1}>0\}$ and, for $r\in\R^d$, $w_r=(-2\kappa r,1)/N_r$ with $N_r=\sqrt{1+4\kappa^2|r|^2}$.

\begin{lemma}\label{lem:relev}
\begin{enumerate}[label=(\roman*),nosep]
\item For $y,y',r\in\R^d$, $|y-r|^2-|y'-r|^2=\frac{N_r}\kappa\langle w_r,P(y)-P(y')\rangle$. The map $r\mapsto w_r$ is a homeomorphism from $\R^d$ onto $U_+$, taking the bisector $H_{yy'}$ to $(P(y)-P(y'))^\perp\cap U_+$; ranking by increasing distance from $r$ is ranking by increasing values of $\langle w_r,P(\cdot)\rangle$.
\item For a finite family $Y$, write $D_Y^{\mathbb S}(w)$ for the cell containing $w$ in the arrangement of the great spheres $(P(y)-P(y'))^\perp$, $y,y'\in Y$. The image of $D_Y(r)$ is $D_Y^{\mathbb S}(w_r)\cap U_+$. Consequently, $s(D_Y(r))\le s(D_Y^{\mathbb S}(w_r))$, and if $H_{ab}$ intersects $D_Y(r)$, then $(P(a)-P(b))^\perp$ intersects $D_Y^{\mathbb S}(w_r)$. These relations are equalities when $D_Y^{\mathbb S}(w_r)\subset U_+$.
\end{enumerate}
\end{lemma}

\begin{proof}
(i) We have $\langle(-2\kappa r,1),P(y)-P(y')\rangle=\kappa\big(|y|^2-|y'|^2-2\langle r,y-y'\rangle\big)=\kappa\big(|y-r|^2-|y'-r|^2\big)$. The map $r\mapsto w_r$ is the composition of $r\mapsto(-2\kappa r,1)$ and radial projection onto $\Sd$, which is a homeomorphism from the affine hyperplane $\{x_{d+1}=1\}$ to $U_+$. (ii) The cell containing $r$ is the set of points that are not separated from $r$ by any bisector; its image is therefore the set of points in $U_+$ that are not separated from $w_r$ by any great sphere. A facet of $D_Y(r)$ supported by $H_{ab}$ maps to an open subset of $(P(a)-P(b))^\perp\cap\partial D^{\mathbb S}_Y(w_r)$, which is contained in a facet; distinct facets are supported by distinct bisectors. The rest is immediate.
\end{proof}

For $w=(a,b)\in\overline H$, set $h_w(y)=\langle w,P(y)\rangle=\langle a,y\rangle+b\kappa|y|^2$, with gradient $a+2b\kappa y$, and let $\mu_w$ be the law of $P(Y)$ when $Y$ has density $f$. If $b>0$, then $h_w(y)=b\kappa\big(|y-r_w|^2-|r_w|^2\big)$ with $r_w=-a/(2b\kappa)$, and its level sets are spheres centred at $r_w$. If $b=0$, they are hyperplanes orthogonal to $a$. Set
\[
H_1=\{w\in\overline H:\ b>0,\ |r_w|\le r_K/2\},\qquad H_2=\{w\in\overline H:\ b=0\}\cup\{w:\ b>0,\ |r_w|\ge r_K/2\},
\]
two compact sets that cover $\overline H$. Let $\iota_w:\R^d\to w^\perp$ be the isomorphism $\iota_w(v)=(v,2\kappa\langle r_w,v\rangle)$ when $b>0$. For any $y,y'$, writing $m=(y+y')/2$, we have $P(y')-P(y)=(y'-y,\,2\kappa\langle m,y'-y\rangle)$. If, in addition, $y$ and $y'$ lie on the same sphere centred at $r_w$, then $\langle m-r_w,y'-y\rangle=0$, and hence $P(y')-P(y)=\iota_w(y'-y)$.

\begin{proposition}\label{prop:verif}
There exist parameters $(\bar c,a,\ell_0,\ell_1,\tau_0,\beta)$, depending only on $d$, $r_K$, $D$, $\lambda$, and $\Lambda$, such that $(\mu_w,w)$ satisfies assumptions (A) for every $w\in\overline H$, with $B=B_*$.
\end{proposition}

\begin{proof}
\emph{(A0).} Since the law of $Y$ has a density, the heights $h_w(y_i)$ are almost surely distinct, and the vectors $P(y_i)-P(y_j)$ are pairwise non-collinear.

\emph{(A1).} Set $b_0=1/(8\kappa D)$. If $b\le b_0$, then $|\nabla h_w|\ge\sqrt{1-b^2}-2b\kappa D\ge\frac12$ on $K$. The coarea formula gives $\phi_w(h)=\int_{h_w^{-1}(h)\cap K}f/|\nabla h_w|\,d\sigma\le2\Lambda\,\sigma(h_w^{-1}(h)\cap B(0,D))\le C_dD^{d-1}\Lambda$, since the area of the intersection of a sphere or hyperplane with $B(0,D)$ is at most $C_dD^{d-1}$. If $b>b_0$, then $|r_w|\le1/(2b_0\kappa)=4D$, and $h_w=b\kappa t-b\kappa|r_w|^2$ with $t=|Y-r_w|^2\le25D^2$. The density of $t$ is at most $\frac{|\mathbb S^{d-1}|}2(5D)^{d-2}\Lambda$ (polar coordinates centred at $r_w$), so $\phi_w\le\frac{|\mathbb S^{d-1}|}2(5D)^{d-2}\Lambda\cdot8D$.

\emph{Regions and intervals.} For $w\in H_1$, set $G_w=\{r_K/8<|y-r_w|<r_K/4\}\subset B(0,3r_K/4)\subset K$ and $J_w=h_w\big(\{|y-r_w|\in[r_K/7,r_K/5]\}\big)$. The level sets corresponding to values in $J_w$ are entire spheres contained in $G_w$, on which $|\nabla h_w|=2b\kappa|y-r_w|$ is bounded above and below by positive constants, since $b\ge(1+\kappa^2r_K^2)^{-1/2}$. The length of $J_w$ is $b\kappa r_K^2(\frac1{25}-\frac1{49})$, which is bounded below by a positive constant. For $w\in H_2$, set $G_w=B(0,r_K/4)$ and $J_w=[-\ell_0,\ell_0]$, with $\ell_0=r_K/100$; note that $h_w(0)=0$. On $G_w$, $|\nabla h_w|\ge0.49$: if $b\le b_0$, this is the preceding estimate; if $b>b_0$, then $|\nabla h_w|=2b\kappa|y-r_w|\ge b\kappa|r_w|=|a|/2\ge0.49$, since $|r_w|\ge r_K/2$ implies $|a|=2b\kappa|r_w|\ge\kappa r_K/\sqrt{1+\kappa^2r_K^2}$. In both cases, $|\nabla h_w|\le C_\nabla$ on $G_w$. For $h\in J_w$, the level set $L_h=h_w^{-1}(h)$ is at distance at most $\ell_0/0.49\le r_K/49$ from $0$.

\emph{(A2).} By the coarea formula, $\phi_w(h)\ge\lambda\,\sigma(L_h\cap G_w)/C_\nabla$, and $\sigma(L_h\cap G_w)$ is bounded below by a positive constant: it is an entire sphere of radius at least $r_K/7$ if $w\in H_1$, and a cap or a hyperplane disk passing at distance at most $r_K/49$ from the centre of $B(0,r_K/4)$ if $w\in H_2$.

\emph{Lower bound on the conditional distributions.} For almost every $h$, the conditional distribution of $Y$ given $h_w(Y)=h$ has density $f/(\phi_w(h)|\nabla h_w|)$ with respect to the surface measure $\sigma_h$ on $L_h\cap K$. It is therefore bounded below by $\frac\lambda{\bar cC_\nabla}\,\sigma_h|_{L_h\cap G_w}$. Thus the quantity in (A3) is at least $(\lambda/(\bar cC_\nabla))^2\,\Gamma(w,h,h',c)$, where $c$ is the centre of the cap and
\[
\Gamma(w,h,h',c)=\sigma_h\otimes\sigma_{h'}\Big(\big\{(y,y')\in(L_h\cap G_w)\times(L_{h'}\cap G_w):\ |\pi_w(\Delta)|>\ell_1,\ \angle(\pi_w(\Delta),c)<\tfrac\pi{12}\big\}\Big),
\]
where $\Delta=P(y')-P(y)$ and $\pi_w$ is the orthogonal projection onto $w^\perp$. Set $\ell_1=r_K/100$.

\emph{Coverage along the diagonal.} We show that $\Gamma(w,h,h,c)>0$ for every $w\in\overline H$, $h\in J_w$, and unit vector $c\in w^\perp$. It is enough to find $y,y'\in L_h$, in the interior of $G_w$, such that $|\Delta|\ge4\ell_1$ and $\angle(\Delta,c)\le\pi/16$: by continuity, nearby pairs in $L_h\times L_h$ then form a set of positive measure. When $h=h'$, we have $\Delta\in w^\perp$.

\emph{Case $w\in H_1$.} The set $L_h$ is an entire sphere $S(r_w,\rho)$, with $\rho\ge r_K/7$. Let $v=\iota_w^{-1}(c)/|\iota_w^{-1}(c)|$ and let $\xi$ be a unit vector orthogonal to $v$. The points $r_w+\rho(\cos\frac\pi6\,\xi\mp\sin\frac\pi6\,v)$ lie on $L_h$, are at distance $\rho$ from one another, and satisfy $\Delta=\iota_w(\rho v)$, which has exactly the direction $c$.

\emph{Case $w\in H_2$, $b>0$.} Choose $y_c\in L_h$ with $|y_c|\le r_K/49$, and set $r=r_w$ and $\rho=|y_c-r|\le1.05|r|$. For $y_0\in L_h\cap B(0,r_K/8)$ and a unit tangent vector $v$ at $y_0$, that is, $\langle v,y_0-r\rangle=0$, the points $r+\rho\cos\varphi\,\frac{y_0-r}{\rho}\pm\rho\sin\varphi\,v$, with $\rho\sin\varphi\in[2\ell_1,r_K/16]$, lie on $L_h$ and in $B(0,r_K/4)$, and $\Delta$ has exactly the direction of $\iota_w(v)$. The points of $L_h$ at distance at most $r_K/10$ from $y_c$ lie in $B(0,r_K/8)$; their normals $(y_0-r)/\rho$ fill a cap centred at $n_0=(y_c-r)/\rho$ with angular radius at least $\alpha=r_K/(10\rho)\ge0.095\,r_K/|r|$. The angle between $n_0$ and $-r/|r|$ is at most $\frac\pi2|y_c|/|r|\le0.033\,r_K/|r|$. Hence the normals contain the cap centred at $-r/|r|$ with radius $\alpha'=0.062\,r_K/|r|$. A unit vector $v$ is orthogonal to one of these normals whenever $|\langle v,r/|r|\rangle|\le\sin\alpha'$. If instead $|\langle v,r/|r|\rangle|>\sin\alpha'\ge0.039\,r_K/|r|$, decompose $\iota_w(v)=\langle v,\hat r\rangle\iota_w(\hat r)+(v-\langle v,\hat r\rangle\hat r,0)$, where $\hat r=r/|r|$. These two terms are orthogonal, and $|\iota_w(\hat r)|\ge2\kappa|r|$, so the tangent of the angle between $\iota_w(v)$ and the axis $\iota_w(\hat r)$ is at most $1/(0.039\,r_K\cdot2\kappa)<0.051<\tan\frac\pi{48}$. Thus every direction in $w^\perp$ at angular distance at least $\pi/48$ from the axis is attained exactly.

\emph{Case $w\in H_2$, $b=0$.} We have $w=(a,0)$ and $w^\perp=\{(v,s):\langle a,v\rangle=0\}$. Chords of the hyperplane $L_h$, with midpoint $m\in L_h\cap B(0,r_K/8)$ and direction $v\perp a$, yield $\Delta$ in the direction $(v,2\kappa\langle m,v\rangle)$. Since $\langle m,v\rangle$ ranges over $[-r_K/10,r_K/10]$, every direction $(v,s)$ such that $|s|\le(\kappa r_K/5)|v|$ is attained; that is, every direction whose angle with $(0,1)$ has tangent at least $5/(\kappa r_K)<\tan\frac\pi{48}$.

In each of the last two cases, if $c$ is at angular distance at least $\pi/48$ from the axis, choose $\Delta$ in direction $c$. Otherwise, choose the direction $\theta$ obtained by moving $c$ away from the axis by an angle $\pi/16$ along a great circle; this direction is attained, and $\angle(\theta,c)=\pi/16$.

\emph{Uniformity.} On each of the compact sets $\Omega_i=\{(w,h,h',c):\ w\in H_i,\ h,h'\in J_w,\ |h-h'|\le1,\ c\in w^\perp,\ |c|=1\}$, the function $\Gamma$ is lower semicontinuous. Indeed, the surfaces $L_h\cap G_w$ admit local parametrizations that depend continuously in the $\mathcal C^1$ sense on $(w,h)$: polar coordinates around $r_w$ on $H_1$, and graphs given by the implicit function theorem on $H_2$, since $|\nabla h_w|\ge0.49$. The condition defining $\Gamma$ is open, and Fatou's lemma gives the claim. Thus $Z_i=\{\Gamma=0\}\cap\Omega_i$ is compact and, by the preceding step, disjoint from the diagonal $\{h=h'\}$. Hence there exists $\tau_0>0$ such that $\Gamma>0$ on $\{|h-h'|\le\tau_0\}\cap\Omega_i$, and, by lower semicontinuity on this compact set, $\Gamma\ge\Gamma_0>0$. Set $\beta=(\lambda/(\bar cC_\nabla))^2\Gamma_0$.
\end{proof}

\begin{corollary}[uniform Euclidean bounds]\label{cor:boundsE}
There exists $C$ such that, for every $z\in\R^d$, every $M\ge1$, and all $a,b\in K$, with $o$ of density $f$ and independent of $Y$:
\[
R_f(z,M)\le C,\quad \E\,\#\{i:H_{ay_i}\cap D_Y(z)\ne\varnothing\}\le\frac CM,\quad \P\big(H_{ob}\cap D_Y(z)\ne\varnothing\big)\le\frac C{M^2},
\]
\[
\E\tbinom{\kappa_M(z)}2\le\frac C{M^2},\qquad 0\le R_f(z,M)-2S_f(z,M+1)\le\frac CM .
\]
\end{corollary}

\begin{proof}
By Lemma~\ref{lem:relev}, the Euclidean quantities at $z$ are bounded above by the spherical quantities at $w_z$ for the law $\mu_{w_z}$, and $|P(a)|,|P(b)|\le B_*$. Propositions~\ref{prop:pointfixe}, \ref{prop:reloc-facettes}, and~\ref{prop:verif} give the first four bounds. The last follows from the geometric part of the proof of Proposition~\ref{prop:reloc-facettes}, which also holds in $\R^d$, and from the fourth bound.
\end{proof}

\subsection{Anisotropic Poisson limit}

Let $\sigma$ be the uniform probability measure on $\mathbb S^{d-1}$ and set $\tilde f=f\mathbf 1_K$. For $z\in\R^d$, the pair $(t,u)=(|y-z|^2,(y-z)/|y-z|)$, where $y$ has density $f$, has density
\[
q_z(t,u)=\tfrac{|\mathbb S^{d-1}|}2\,t^{(d-2)/2}\,\tilde f(z+\sqrt t\,u)
\]
with respect to $dt\,\sigma(du)$, that is, $q_z\,dt\,\sigma(du)=\tilde f(z+y)\,dy$,
bounded above by $\bar q_z=\frac{|\mathbb S^{d-1}|}2(|z|+D)^{d-2}\Lambda$. Let $\Theta_z$ be the measure on $\mathbb S^{d-1}$ defined by
\begin{equation}\label{eq:Thetaz}
\Theta_z(B)=\int_0^{\infty}\!\!\int\!\!\int q_z(t,u)\,q_z(t,u')\,2\sqrt t\,|u'-u|\,\mathbf 1_{\{(u'-u)/|u'-u|\in B\}}\,\sigma(du)\,\sigma(du')\,dt ,
\end{equation}
and let $\Pi_z$ be the Poisson point process on $\R^d\setminus\{0\}$ with intensity $\mu_z(d\varrho\,dw)=\varrho^{-2}d\varrho\,\Theta_z(dw)$ in polar coordinates.

\begin{lemma}\label{lem:ThetaE}
The measure $\Theta_z$ is finite, even, and absolutely continuous with respect to $\sigma$. Almost surely, $\Pi_z$ has finitely many points outside every ball centred at $0$, and its points are in general position. The hyperplanes $\{y:\langle y,w\rangle=1/\varrho\}$, for $\varrho w\in\Pi_z$, form a stationary Poisson hyperplane tessellation with directional distribution proportional to $\Theta_z$; its zero cell $Z_z$ has polar $\conv\Pi_z$. Whenever $\conv\Pi_z$ is a polytope containing $0$ in its interior, we have $f_0(\conv\Pi_z)=f_{d-1}(Z_z)$.
\end{lemma}

\begin{proof}
The support of $q_z$ is contained in $\{t\le(|z|+D)^2\}$, which gives finiteness, and evenness follows from the symmetry of~\eqref{eq:Thetaz} in $(u,u')$. The map $(u,u')\mapsto(u'-u)/|u'-u|$ is a submersion outside a null set, so $\Theta_z$, as the image of an absolutely continuous measure, is also absolutely continuous. The same holds for $\mu_z$, giving general position, and $\mu_z(\{\varrho>\varepsilon\})=\Theta_z(\mathbb S^{d-1})/\varepsilon<\infty$. The hyperplane associated with the point $\varrho w$ is at distance $s=1/\varrho$ from the origin, and $\varrho^{-2}d\varrho=ds$: the hyperplane process has intensity $ds\,\Theta_z(dw)$ on $(0,\infty)\times\mathbb S^{d-1}$, which, since $\Theta_z$ is even, is the intensity of a stationary process. The polar of the intersection of the half-spaces $\{\langle y,w\rangle\le1/\varrho\}$ is the convex hull of the points $\varrho w$, and polarity exchanges vertices and facets.
\end{proof}

\begin{theorem}\label{thm:limE}
For every $z\in\R^d$, $\conv\Pi_z$ is almost surely a polytope containing $0$ in its interior, $F_f(z):=\E f_0(\conv\Pi_z)$ is finite, and
\[
and
\]
\end{theorem}

\begin{proof}
\emph{Euclidean polar representation.} Order $Y$ by increasing distance from $z$, set $w_i=y_i-z$, $t_i=|w_i|^2$, and $g_k=2(w_{k+1}-w_k)/(t_{k+1}-t_k)$. Since $|y-z-x|^2=t-2\langle x,w\rangle+|x|^2$, we have $D_Y(z)-z=\{x:\langle x,g_k\rangle<1,\ k<M\}$, and $s(D_Y(z))=f_0(\conv\{g_k\})$ whenever $0$ lies in the interior of the convex hull.

\emph{Convergence of the point cloud.} Let $\Xi_M=\sum_k\delta_{g_k/M^2}$ and $\Xi'_M=\sum_{i<j}\delta_{F_{ij}}$, where $F_{ij}=2(w_{\mathrm{far}}-w_{\mathrm{near}})/(M^2|t_i-t_j|)$. We repeat Lemma~\ref{lem:intensite} and Proposition~\ref{prop:cvloi}, replacing $(h,u)$ with $(t,u)$. For $B\subset\{\varrho>a\}$ with $\mu_z(\partial B)=0$, write $t_2=t_1+\delta/M^2$,
\[
M^2\,\P(t_1<t_2,\ F_{12}\in B)=\int\!\!\int_0^{2D'/a}\!\!\int\!\!\int q_z(t,u)\,q_z\Big(t+\frac\delta{M^2},u'\Big)\,\mathbf 1_{\{F_{12}\in B\}}\,\sigma(du)\sigma(du')\,d\delta\,dt ,
\]
where $D'=2D$, since $|w_2-w_1|\le2D$. Replacing $q_z(t+\delta/M^2,u')$ by $q_z(t,u')$ incurs an error of at most $\bar q_z\int_0^{2D'/a}\|q_z(\cdot+\delta/M^2,\cdot)-q_z\|_{L^1(dt\,\sigma)}\,d\delta$, which tends to $0$ by continuity of translations in $L^1$. Next, $F_{12}\to\Delta_0/\delta$, where $\Delta_0=2\sqrt t\,(u'-u)$, and the change of variables $\varrho=|\Delta_0|/\delta$ from the proof of Lemma~\ref{lem:intensite} gives the limit $\mu_z(B)$. The Chen--Stein bounds, with $p_\alpha\le4\bar q_zD'/(aM^2)$, the estimate for non-consecutive pairs, and Kallenberg's criterion apply unchanged: $\Xi_M\to\Pi_z$ in distribution.

\emph{Passing to lifted coordinates.} Let $w=w_z$, $c_1=N_z/(2\kappa)$, $c_2=2\kappa z/N_z$, and let $\iota(v)=(v,2\kappa\langle z,v\rangle)$ be the isomorphism from $\R^d$ onto $w^\perp$. For two points $y_a,y_b$, Lemma~\ref{lem:relev}(i) gives $\langle w,P(y_a)-P(y_b)\rangle=\kappa(t_a-t_b)/N_z$, and $(P(y_a)-P(y_b))^\perp$, an element of $w^\perp$ whose first $d$ coordinates are $y_a-y_b+\frac{\kappa(t_a-t_b)}{N_z}\cdot\frac{2\kappa z}{N_z}$, is the image under $\iota$ of this vector. It follows that the vectors $g^{\mathbb S}$ in the height model $(\mu_w,w)$ are, up to reindexing, the vectors $-\iota(c_1g_k+c_2)$. Set $\Xi^{\mathbb S}_M=\sum_k\delta_{g^{\mathbb S}_k/M^2}$; since $c_2/M^2\to0$, we have $\Xi^{\mathbb S}_M\to\Pi^{\mathbb S}_z:=-\iota(c_1\Pi_z)$ in distribution, and $f_0(\conv\Pi^{\mathbb S}_z)=f_0(\conv\Pi_z)$.

\emph{Conclusion.} We follow the proof of Theorem~\ref{thm:limite-S} for $\Xi^{\mathbb S}_M$ and $\Pi^{\mathbb S}_z$, using Lemma~\ref{lem:inf} and Proposition~\ref{prop:pointfixe}(i) for $(\mu_w,w)$ (Proposition~\ref{prop:verif}), and using $|P^\perp|\le B_*$ in Step~2. On the event $\{\rho^*\ge2\varepsilon M^2\}$, the spherical cell is contained in the gnomonic ball of radius $1/(\varepsilon M^2)$ centred at $w_z\in U_+$, hence in $U_+$ for sufficiently large $M$, and $s(D_Y(z))=s(D_Y^{\mathbb S}(w_z))$ (Lemma~\ref{lem:relev}); outside this event, $s(D_Y(z))\le s(D_Y^{\mathbb S}(w_z))$. Only Step~4 changes, since $\Pi^{\mathbb S}_z$ is not isotropic. For each closed cap $\overline\Theta_j$, the set $K_j=\{x:\ x/|x|\in\overline\Theta_j,\ |x|\ge2\varepsilon\}\cup\{\infty\}$ is compact in $E$, and $\{\xi:\xi(K_j)=0\}$ is open in the vague topology. The Portmanteau theorem and Lemma~\ref{lem:inf} give $\P(\Pi^{\mathbb S}_z(K_j)=0)\le\liminf_M\P(\Xi^{\mathbb S}_M(K_j)=0)\le\liminf_M\P(\rho^*<2\varepsilon M^2)\le Ce^{-\gamma/(2\varepsilon)}$, replacing the explicit Poisson bound in Step~4. In particular, $\conv\Pi_z$ is almost surely a polytope containing $0$ in its interior; then, by Fatou's lemma as in the proof of Theorem~\ref{thm:limite-S}, $f_0(\conv\Pi_z)$ is integrable and $S_f(z,M)\to F_f(z)$. Finally, $R_f(z,M)\to2F_f(z)$ by Corollary~\ref{cor:boundsE}.
\end{proof}

\begin{proposition}\label{prop:BS}
If $d=2$, $F_f(z)\le\pi^2/2$; if $d=3$, $F_f(z)\le\frac23\pi^2+2$, for every $z\in\R^d$.
\end{proposition}

\begin{proof}
For the zero cell $Z$ of a stationary Poisson hyperplane tessellation with an even directional distribution, we have $\E f_0(Z)=2^{-d}d!\,V_d(L)V_d(L^\circ)$, where $L$ is the associated zonoid, which is convex and centrally symmetric~\cite[p.~376]{SW08}; see also~\cite[(6.3)]{MM21}. The Blaschke--Santaló inequality gives $V_d(L)V_d(L^\circ)\le\omega_d^2$~\cite{Sch14}, hence $\E f_0(Z_z)\le2^{-d}d!\,\omega_d^2$. If $d=2$, $f_1(Z_z)=f_0(Z_z)$ and the upper bound is $\pi^2/2$. If $d=3$, the directional distribution has a density, so the hyperplanes are almost surely in general position, $Z_z$ is simple, and $f_2=f_0/2+2$; the upper bound is $\frac12\cdot\frac34\cdot\frac{16\pi^2}9+2=\frac23\pi^2+2$. The evenness and absolute continuity of $\Theta_z$ follow from Lemma~\ref{lem:ThetaE}.
\end{proof}

\subsection{Exact constant}

\begin{lemma}[Euclidean transfer]\label{lem:transE}
Let $S=\{\sigma_1,\dots,\sigma_k\}$, $o=\sigma_{k+1}$, and, for $z\in\R^d$, let $\kappa_k(z)=\#\{x\in S:H_{ox}\cap D_S(z)\ne\varnothing\}$. If $m=n-k-1\ge2d$, every procedure that inserts $o$ into the ranking of $S$ makes, during this insertion, an expected number of queries at least
\[
\P(\mu_k\ge1)\ \ge\ \frac{b_m}{q_n}\int_{\R^d}\P\big(\kappa_k(z)\ge1\big)\,\nu_f(dz).
\]
\end{lemma}

\begin{proof}
If $\mu_k\ge1$, the position of $o$ in the ranking of $S$ is not determined by the answers obtained so far, and every insertion procedure must ask at least one query; for the algorithm in Section~\ref{sec:algo}, this is Lemma~\ref{lem:records}. Let $T$ be the set of the $m$ remaining objects, independent of $(S,o)$. Fix a linear form $\psi$ that is constant on no edge of $\cA_O$. Every family of $d$ disjoint pairs from $T$ defines a vertex $v$ of $\cA_O$, through which exactly $d$ bisectors pass (Lemma~\ref{lem:pgE}). Exactly one of the $2^d$ local cones at $v$ is contained in $\{\psi\ge\psi(v)\}$, and the corresponding fine cell has $v$ as its unique minimizer of $\psi$; distinct vertices thus give distinct fine cells. Let $C$ be a cell of $\cA_S$. If $v\in C$, then almost surely $v$ is in the interior of $C$, and the associated fine cell is contained in $C$. Therefore, the number $N_C$ of fine cells contained in $C$ satisfies
\[
\E[N_C\mid S,o]\ \ge\ b_m\,\nu_f(C).
\]
Since the cell $c$ is uniform among the $q_n$ cells, and $\mu_k$ depends only on the cell $D_S(c)$ of $\cA_S$ that contains it,
\[
\P(\mu_k\ge1)=\frac1{q_n}\E\sum_{C\in\cA_S}N_C\mathbf 1_{\{\mu(C)\ge1\}}\ge\frac{b_m}{q_n}\E\int\mathbf 1_{\{\mu(D_S(z))\ge1\}}\,\nu_f(dz),
\]
and Fubini’s theorem completes the proof.
\end{proof}

\begin{proof}[Proof of Theorem~\ref{thm:euclintro}]
\emph{Lower bound.} By Lemma~\ref{lem:transE}, $\E[Q_{k+1}]\ge\frac{b_{n-k-1}}{q_n}\int p_k\,d\nu_f$, where $p_k(z)=\P(\kappa_k(z)\ge1)$. The inequality $\mathbf 1_{\{\kappa\ge1\}}\ge\kappa-\binom\kappa2$, Corollary~\ref{cor:boundsE}, and Theorem~\ref{thm:limE} give $\liminf_k k\,p_k(z)\ge2F_f(z)$ for every $z$. By Fatou's lemma, $L:=2\int F_f\,d\nu_f\le\liminf_k\int k\,p_k\,d\nu_f$. For $\varepsilon>0$ and sufficiently large $k$, $\int p_k\,d\nu_f\ge(L-\varepsilon)/k$. Sum over $k\le\lambda n$, using $b_{n-k-1}/q_n\ge(1-\lambda)^{2d}-o(1)$ (Lemma~\ref{lem:qE}), and then let $\varepsilon$, followed by $\lambda$, tend to $0$.

\emph{Upper bound.} For a family $\cB$ of labels of rank $d$, let $v_\cB$ be its vertex, a function of the positions of the objects in $Q_\cB=\bigcup\cB$, and let $\tilde n_\cB$ be the number of local regions at $v_\cB$ on which $\psi\ge\psi(v_\cB)$. We have $\tilde n_\cB\le L_d$, the maximum number of regions of a central arrangement of at most $\binom{2d}2$ hyperplanes in $\R^d$, and $\tilde n_\cB=1$ for $d$ disjoint pairs. By Lemma~\ref{lem:rep}, every cell has a representative, except for $O(n^{2d-2})$ cells, and the map associating with a cell its representative and local region is injective. If $c$ has representative $v_\cB$, almost surely no bisector of objects outside $Q_\cB$ passes through $v_\cB$, hence $D_S(c)\subseteq D_{Y_\cB}(v_\cB)$, where $Y_\cB=\{x_i:i\le k,\ i\notin Q_\cB\}$ has cardinality $M_\cB\in[k-2d,k]$. Since $q_n$ is deterministic (Lemma~\ref{lem:qE}),
\[
\E[\mu_k]\le\frac1{q_n}\E\sum_\cB\tilde n_\cB F_\cB+\frac{C\,k\,n^{2d-2}}{q_n},
\]
where $F_\cB$ counts the objects $x\in S$ such that $H_{ox}$ intersects $D_{Y_\cB}(v_\cB)$. Conditional on the positions of the objects in $Q_\cB$ and on $\psi$, the remaining objects are i.i.d. with density $f$, and Corollary~\ref{cor:boundsE} applies at $z=v_\cB$.
\begin{itemize}[nosep]
\item For families of $d$ disjoint pairs not containing $k+1$, of which there are at most $b_n$, $v_\cB$ has distribution $\nu_f$, and $\E[F_\cB]\le\E_{Z\sim\nu_f}[R_f(Z,M_\cB)]/(M_\cB+1)+2dC/M_\cB^2$.
\item The other families not containing $k+1$ number $O(n^{2d-1})$, and each contributes at most $L_d(C/(k-2d+1)+2dC/(k-2d)^2)$.
\item The families containing $k+1$ number $O(n^{2d-1})$, and each contributes at most $L_d(C/(k-2d)+2d)$.
\end{itemize}
After division by $q_n\sim b_n$ and summation over $k<n$, the last two types and the cells without a representative contribute $O(1)$. It remains to bound $\sum_k\sup_{M\in[k-2d,k]}\E_{\nu_f}[R_f(Z,M)]/(k-2d+1)$. Since $R_f\le C$, this gives $\E[M_n]\le C(1+\ln n)$; by dominated convergence and Theorem~\ref{thm:limE}, $\E_{\nu_f}[R_f(Z,M)]\to2\int F_f\,d\nu_f$, which yields the asymptotic upper bound.

\emph{Dimensions $2$ and $3$.} This is Proposition~\ref{prop:BS}.
\end{proof}

\subsection{Rotation-invariant distributions and refutation}

\begin{lemma}[projection]\label{lem:proj}
Assume $d\ge3$, and suppose that $K$ and $f$ are invariant under rotations about the origin. Then $F_f(z)\ge F_{d-1}$ for every $z\in\R^d$.
\end{lemma}

\begin{proof}
Let $e$ be a unit vector, equal to $z/|z|$ if $z\ne0$, and let $E=e^\perp$, of dimension $d-1\ge2$. Rotations fixing $e$ also fix $z$ and preserve $f$; by~\eqref{eq:Thetaz}, they preserve $\Theta_z$. Let $P_E$ be orthogonal projection onto $E$. By the mapping theorem for Poisson processes, $P_E\Pi_z$ is a Poisson process on $E\setminus\{0\}$. The change of variables $s=\varrho|P_Ew|$, for which $\varrho^{-2}d\varrho=|P_Ew|\,s^{-2}ds$, shows that its intensity is $s^{-2}ds\,\Theta_z^E(d\theta)$, where $\Theta_z^E(B)=\int|P_Ew|\,\mathbf 1_{\{P_Ew/|P_Ew|\in B\}}\,\Theta_z(dw)$ is finite and nonzero, since $\Theta_z$ is absolutely continuous (Lemma~\ref{lem:ThetaE}). This measure is invariant under all rotations of $E$, and hence is proportional to the uniform measure. Thus, up to a homothety, $P_E\Pi_z$ is the process $\Pi_{d-1,1}$ with intensity $\|x\|^{-d}dx$ on $E\simeq\R^{d-1}$, and $\E f_0(\conv P_E\Pi_z)=F_{d-1}$ by Lemma~\ref{lem:Pi} in dimension $d-1$. Finally, $\conv P_E\Pi_z=P_E\conv\Pi_z$, and every vertex of the image of a polytope under a linear map is the image of a distinct vertex of that polytope; hence $f_0(\conv P_E\Pi_z)\le f_0(\conv\Pi_z)$, and we take expectations.
\end{proof}

\begin{proof}[Proof of Theorem~\ref{thm:contre}]
The lower-bound argument in the proof of Theorem~\ref{thm:euclintro} uses only $Q_{k+1}\ge\mathbf 1_{\{\mu_k\ge1\}}$; it therefore applies to every insertion procedure and gives $\liminf_n\E[M_n]/\ln n\ge2\int F_f\,d\nu_f\ge2F_{d-1}$ by Lemma~\ref{lem:proj}. The expectation is also over the configuration, which is almost surely in general position (Lemma~\ref{lem:pgE}); for sufficiently large $n$, there is therefore a realization for which the expectation over the ranking and insertion order is at least $(2F_{d-1}-\varepsilon)\ln n$. If $\E[M_n]\le C\,d\ln n+K_d$ held for every configuration, we would obtain $2F_{d-1}\le Cd$ for every $d\ge3$, contradicting $F_{d-1}\sim\sqrt{2\pi/3}\,d^{3/2}$~\cite{Kab23}. For Theorem~3 of~\cite{JN11}, take $C=\lceil2da\rceil/(d\ln2)\le(2a+1)/\ln2$.
\end{proof}

%======================================================================
\section{Discussion}\label{sec:discussion}
%======================================================================

\paragraph{Numerical data, spherical model.}
Table~\ref{tab:num} compares the simulations with the exact limits given by Theorem~\ref{thm:limite}; the values of $F_d=\pi A[d,1]$ were obtained by numerical integration of Kabluchko’s formula.

\begin{table}[ht]
\centering
\begin{tabular}{lccc}
\toprule
& $d=2$ & $d=3$ & $d=4$\\
\midrule
$F_d$ (exact) & $4.935$ & $8.580$ & $12.820$\\
$S_d(M)$ (simulated), $M=4000$ & $4.96\ (0.06)$ & $8.69\ (0.10)$ & $12.8\ (0.2)$\\
\midrule
$2F_d$ (exact) & $9.87$ & $17.16$ & $25.64$\\
$R_d(M)$ (simulated), $M=60$ & $10.3\ (0.3)$ & $17.7\ (0.6)$ & $26.5\ (1.1)$\\
$R_d(M)$ (simulated), $M=200$ & $10.1\ (0.3)$ & $17.6\ (0.5)$ & $24.1\ (0.9)$\\
\bottomrule
\end{tabular}
\caption{Exact limits and simulation estimates (standard errors in parentheses). For $d=5,6,8$, $F_d\approx17.58$, $22.81$, and $34.54$.}
\label{tab:num}
\end{table}

\paragraph{Numerical data, Euclidean model.}
For $f$ uniform on the unit disk ($d=2$), the measure $\Theta_z$ is computed by Monte Carlo from~\eqref{eq:Thetaz}, and then $F_f(z)=\frac12V_2(L)V_2(L^\circ)$ is obtained from Schneider’s formula recalled in the proof of Proposition~\ref{prop:BS}. We obtain $F_f(z)\approx4.935$ for $z=(0,0)$ and $z=(0.5;0)$, and approximately $4.927$ for $z=(0.8;0)$; the simulations give $S_f(z,10\,000)=4.965\pm0.030$ and $4.971\pm0.029$ for the first two points. Outside the support, $S_f(z,2000)$ is $4.77$, $4.92$, $4.87$, $4.98$, and $4.91$ for $|z|=1.2$, $2$, $5$, $20$, and $200$ (standard error of order $0.08$). We find $\nu_f(K^\circ)\approx0.792$ and $\E_{\nu_f}[S_f(Z,2000)]=4.914\pm0.018$, giving a predicted constant $2\int F_f\,d\nu_f\approx9.83$, slightly below $\pi^2$. Finally, we simulated the algorithm itself under the uniform distribution over all cells, sampling a uniform cell using Lemma~\ref{lem:rep}: for $n=400$ and $200$ samples, the exact expected cost of an insertion (Lemma~\ref{lem:records}), multiplied by $k$, is $8.98\pm0.28$, $9.56\pm0.28$, and $9.83\pm0.34$ on average over $k\in[20,40)$, $[40,80)$, and $[80,160)$, respectively.

\paragraph{Consequences for the theorem of Jamieson and Nowak.}
Theorem~3 of~\cite{JN11} states that $\E[M_n]\le\lceil2da\rceil\log_2n$ for every configuration in general position, where $a$ is the constant in their Lemma~4, claimed to be independent of $k$. The situation can be summarized as follows.
\begin{enumerate}[label=(\roman*),nosep]
\item The proof is invalid: Lemma~3 is false (Remark~\ref{rem:JN3}), and Lemma~4 is not proved.
\item If $a$ is an absolute constant, the theorem is false (Theorem~\ref{thm:contre}). The lower bound applies to every insertion variant, in particular to the binary search used in the proofs of~\cite{JN11} (Appendix~A.1).
\item If $a$ is allowed to depend on $d$, the statement reduces to $\E[M_n]=O_d(\log n)$ for every configuration in general position. This has neither been proved nor refuted; our results establish it, with the exact constant, on average over random configurations.
\item For cospherical objects in $\R^{d+1}$, all bisectors pass through the origin, so a reference point $r\ne0$ and the point $r/|r|$ on the sphere induce the same ranking: the spherical model is exactly the model of~\cite{JN11} in dimension $d+1$, up to the general-position assumption.
\end{enumerate}

\paragraph{Scope.}
The cells whose representative lies outside the support are not negligible: for points uniformly distributed in the unit disk, the proportion of arrangement vertices lying outside the disk is $0.205$, $0.215$, and $0.202$ for $n=20$, $40$, and $60$, respectively, with a tail of order $1/R$. The lifting treats them in the same way as the other cells. The additive constants and rates of convergence depend on $d$, $K$, and $f$ without explicit control; in the spherical model, this comes from covering the sphere with $e^{\Theta(d)}$ caps, and in the Euclidean model, from the compactness argument in Proposition~\ref{prop:verif}.

%======================================================================
\section{Conclusion and open questions}\label{sec:conclusion}
%======================================================================

The expected cost of the insertion algorithm of Jamieson and Nowak is governed by a geometric constant: the expected number of facets of a Poisson zero cell, or of its anisotropic analogue. For random configurations, we have established the exact asymptotic cost, $2F_d\ln n$ on the sphere and $2\big(\int F_f\,d\nu_f\big)\ln n$ in the Euclidean model, under precisely the distribution of~\cite{JN11}. Rotation-invariant distributions yield configurations in general position that force every insertion procedure to make at least $(2F_{d-1}-\varepsilon)\ln n$ queries: the linear dependence on $d$ claimed by Jamieson and Nowak is false.

Several questions remain open.
\begin{enumerate}[label=(\arabic*),nosep]
\item \emph{Fixed configuration.} For an arbitrary configuration in general position, we can neither prove nor refute that $\E[M_n]\le C_d\log n$; our methods rely on averaging over configurations.
\item \emph{Uniformity in the dimension.} An absolute-constant bound $\E[M_n]\le C\,d^{3/2}\log n$, valid for all $n$ and $d$, remains to be established.
\item \emph{Value of the Euclidean constant.} The constant $2\int F_f\,d\nu_f$ is identified but not computed in general. In dimension~$2$, it is at most $\pi^2$, with equality only if the associated zonoids are almost surely ellipses; simulations give approximately $9.83$ for the uniform distribution on the disk.
\item \emph{Explicit counterexamples.} Theorem~\ref{thm:contre} is an existence proof; an explicit nested family of configurations remains to be constructed.
\item \emph{Beyond insertion.} Our lower bound applies to every procedure that inserts objects in a random order. It is not known whether an adaptive algorithm using only comparisons $q_{xy}$, but not based on insertion, can achieve an average of $O(d\log n)$ queries, as is possible with richer queries~\cite{KLM18,HKLM20}.
\end{enumerate}

\end{document}